\documentclass[11pt, noadjust, reqno]{amsart}
\usepackage[dvipsnames]{xcolor}
\usepackage[utf8]{inputenc}
\usepackage{amssymb,amsmath,amsthm,amsfonts,fullpage,float,latexsym,bbm,microtype,cite,fancyvrb}
\usepackage{tikz}
\usepackage{enumerate}
\usetikzlibrary{decorations.pathreplacing}
\usepackage{hyperref}
\hypersetup{colorlinks=true, linkcolor=blue, citecolor=magenta, filecolor=magenta, urlcolor=magenta}
\usepackage{bm}
\allowdisplaybreaks[1]
\usepackage[T1]{fontenc}
\usepackage{enumitem}
\usepackage{wasysym}
\usepackage{tikz-3dplot}
\usetikzlibrary {3d}
\usepackage{xcolor}
\usepackage[colorinlistoftodos]{todonotes}

\makeatletter
\newtheorem*{rep@theorem}{\rep@title}\newcommand{\newreptheorem}[2]{%
\newenvironment{rep#1}[1]{%
\def\rep@title{\bf #2 \ref{##1}}%
\begin{rep@theorem}}%
{\end{rep@theorem}}}
\makeatother
\newreptheorem{theorem}{Theorem}

\newtheorem{theorem}{Theorem}[section]
\newtheorem{proposition}[theorem]{Proposition}

\newtheorem{lemma}[theorem]{Lemma}
\newtheorem{corollary}[theorem]{Corollary}
\theoremstyle{definition}
\newtheorem{remark}[theorem]{Remark}

\newtheorem{definition}[theorem]{Definition}

\newtheorem{example}[theorem]{Example}

\DeclareMathOperator{\NCQym}{NCQSym}
\DeclareMathOperator{\Cox}{Cox}
\newcommand{\stirlingII}[2]{\genfrac{\{}{\}}{0pt}{}{#1}{#2}}

\newcommand{\ZZ}{\mathbb{Z}}
\newcommand{\RR}{\mathbb{R}}
\newcommand{\NN}{\mathbb{N}}
\newcommand{\MC}{\mathcal{C}}
\newcommand{\MA}{\mathcal{A}}

\newcommand{\MS}{\mathcal{S}}
\newcommand{\MM}{\mathcal{M}}
\newcommand{\MF}{\mathcal{F}}

\newcommand{\DOSP}{
    
    \draw[->, thick, gray!70!black] (3.5, 0) -- (4.3, 0) node[right, black] {$x_1$};
    \draw[->, thick, gray!70!black] (0, 3.5) -- (0, 4.3) node[above right, black] {$x_2$};
     \draw[thick, gray!70!black] (-3.5, 0) -- (-4.3, 0);
    \draw[thick, gray!70!black] (0, -3.5) -- (0, -4.3) ;

    \draw[dashed, gray!70, thick] (0,0) circle (3.5);

    \draw[gray!40,thick] (-2.47, -2.47) -- (2.47, 2.47);
    \draw[gray!40,thick] (-2.47, 2.47) -- (2.47, -2.47);

    \draw[gray!40,thick] (0, 3.5) arc [start angle=130.36, end angle=229.64, radius=4.5935];
    \draw[gray!40,thick] (0, 3.5) arc [start angle=49.64, end angle=-49.64, radius=4.5935];
    \draw[gray!40,thick] (-3.5, 0) arc [start angle=139.64, end angle=40.36, radius=4.5935];
    \draw[gray!40,thick] (-3.5, 0) arc [start angle=220.36, end angle=319.64, radius=4.5935];

    \fill[black] (0,0) circle (3pt);
    \fill[black] (0, 3.5) circle (3.5pt);
    \fill[black] (3.5, 0) circle (3.5pt);
    \fill[black] (0, -3.5) circle (3.5pt);
    \fill[black] (-3.5, 0) circle (3.5pt);

    \fill[cyan!80!blue] (-1.4, 1.4) circle (4pt);
    \fill[cyan!80!blue] (1.4, 1.4) circle (4pt);
    \fill[cyan!80!blue] (-1.4, -1.4) circle (4pt);
    \fill[cyan!80!blue] (1.4, -1.4) circle (4pt);
    \node[cyan!80!blue, below left] at (-1.45, 1.3) {\footnotesize ${0|\stackrel{-}{1}\stackrel{+}{2}\stackrel{+}{3}}$};
    \node[cyan!80!blue, above left] at (-1.45, -1.2) {\footnotesize ${0|\stackrel{-}{1}\stackrel{-}{2}\stackrel{+}{3}}$};
    \node[cyan!80!blue, below left] at (2, 1.3) {\footnotesize ${0|\stackrel{+}{1}\stackrel{+}{2}\stackrel{+}{3}}$};
    \node[cyan!80!blue, below left] at (1.3, -1.45) {\footnotesize ${0|\stackrel{+}{1}\stackrel{-}{2}\stackrel{+}{3}}$};

    \node[above right] at (0.1, 3.5) {\small $013|\stackrel{+}{2}$};
    \node[below right] at (3.5, 0) {\small $023|\stackrel{+}{1}$};
    \node[below] at (0, -0.1) {\footnotesize ${012|\stackrel{+}{3}}$};

     \node[blue!80!black] at (1.5, 2.65) {$0\ \brokenvert\stackrel{\pm}{3} |\stackrel{+}{1}|\stackrel{+}{2}$};
    \node[blue!80!black] at (2.4, 1.5) {$0\ \brokenvert\stackrel{\pm}{3} |\stackrel{+}{2}|\stackrel{+}{1}$};

     \node[blue!80!black] at (1.5, -2.65) {$0\ \brokenvert\stackrel{\pm}{3} |\stackrel{+}{1}|\stackrel{-}{2}$};
    \node[blue!80!black] at (2.4, -1.5) {$0\ \brokenvert\stackrel{\pm}{3} |\stackrel{-}{2}|\stackrel{+}{1}$};

     \node[blue!80!black] at (-1.5, 2.65) {$0\ \brokenvert\stackrel{\pm}{3} |\stackrel{-}{1}|\stackrel{+}{2}$};
    \node[blue!80!black] at (-2.4, 1.5) {$0\ \brokenvert\stackrel{\pm}{3} |\stackrel{+}{2}|\stackrel{-}{1}$};

     \node[blue!80!black] at (-1.5, -2.65) {$0\ \brokenvert\stackrel{\pm}{3} |\stackrel{-}{1}|\stackrel{-}{2}$};
    \node[blue!80!black] at (-2.4, -1.5) {$0\ \brokenvert\stackrel{\pm}{3} |\stackrel{-}{2}|\stackrel{-}{1}$};

     \node[blue!80!black] at (2.5, 0) {$0\ \brokenvert\stackrel{\pm}{2} |\stackrel{+}{3}|\stackrel{+}{1}$};
      \node[blue!80!black] at (-2.5, 0) {$0\ \brokenvert\stackrel{\pm}{2} |\stackrel{+}{3}|\stackrel{-}{1}$};
       \node[blue!80!black] at (0, 2.5) {$0\ \brokenvert\stackrel{\pm}{1} |\stackrel{+}{3}|\stackrel{+}{2}$};
        \node[blue!80!black] at (0, -2.5) {$0\ \brokenvert\stackrel{\pm}{1} |\stackrel{+}{3}|\stackrel{-}{2}$};

     \node[blue!80!black] at (0.9,0) {$0\ \brokenvert\stackrel{\pm}{2} |\stackrel{+}{1}|\stackrel{+}{3}$};
     \node[blue!80!black] at (-0.9,0) {$0\ \brokenvert\stackrel{\pm}{2} |\stackrel{-}{1}|\stackrel{+}{3}$};
     \node[blue!80!black] at (0,0.9) {$0\ \brokenvert\stackrel{\pm}{1} |\stackrel{+}{2}|\stackrel{+}{3}$};
     \node[blue!80!black] at (0,-0.9) {$0\ \brokenvert\stackrel{\pm}{1} |\stackrel{-}{2}|\stackrel{+}{3}$};

    \node[rotate=-30] at (2.4, 0.9) {\small $0|\stackrel{+}{2}\stackrel{+}{3}|\stackrel{+}{1}$};
    \node[rotate=45] at (2, 2) {\small $0\ \brokenvert\stackrel{\pm}{3} |\stackrel{+}{1}\stackrel{+}{2}$};
    \node[rotate=30] at (2.4, -0.9) {\small $0|\stackrel{-}{2}\stackrel{+}{3}|\stackrel{+}{1}$};
     \node[rotate=-60] at (1.1, 2.1) {\small $0|\stackrel{+}{1}\stackrel{+}{3}|\stackrel{+}{2}$};
    
    \node at (0, 1.7) {\small $0\ \brokenvert\stackrel{\pm}{1} |\stackrel{+}{2}\stackrel{+}{3}$};
    \node[rotate=45] at (0.6, 0.6) {\small $0|\stackrel{+}{1}\stackrel{+}{2}|\stackrel{+}{3}$};
    \node[rotate=75] at (1.5,-0.8) {\small $0\ \brokenvert\stackrel{\pm}{2} |\stackrel{+}{1}\stackrel{+}{3}$};
    \node[rotate=60] at (-1.2, 2) {\small $0|\stackrel{-}{1}\stackrel{+}{3}|\stackrel{+}{2}$};

    \node[rotate=-45] at (-0.8, 0.7) {\small $0|\stackrel{-}{1}\stackrel{+}{2}|\stackrel{+}{3}$};
    \node[rotate=-45] at (0.8, -0.7) {\small $0|\stackrel{+}{1}\stackrel{-}{2}|\stackrel{+}{3}$};
   
}

\title{Directed arboricity and non-commutative type-$D$ quasisymmetric functions $\NCQym^D$}

\author[Y. Guo]{Yifan Guo}
\address{Department of Mathematics\\
         Brown University, Providence, RI, USA}
\email{yifan\_guo3@brown.edu}

\author[C. Klivans]{Caroline Klivans}
\address{Division of Applied Mathematics\\
         Brown University, Providence, RI, USA}
\email{caroline\_klivans@brown.edu}

\begin{document}

\maketitle
\begin{abstract}
    We introduce directed arboricity which refers to signed edge-colorings of directed graphs, or more generally of oriented matroids, that avoid monochromatic signed circuits. It is the type-$D$ analog of  arboricity for undirected graphs.  In parallel, we introduce the set of non-commutative quasisymmetric functions of type-$D$, denoted by $\NCQym^D$.  We establish basic properties of both concepts.  In particular we show that enumerating directed arboricity is achieved through a specialization of a function in $\NCQym^D$, which we prove is a type-$D$ scheduling polynomial. 
\end{abstract}
\section{Introduction}
Directed arboricity refers to signed edge-colorings of directed graphs (or oriented matroids) that avoid monochromatic signed circuits.  It is the type-$D$ analog of arboricity for undirected graphs (or matroids) first defined in \cite{NashWilliams1961EdgeDisjoint} and subsequently studied in \cite{Edmonds1965}. Motivated by scheduling problems of type-$A$ introduced in \cite{BK15} and its connection to arboricity observed in  \cite{breuer2025arboricitypolynomial}, we develop the corresponding type-$D$ theory of scheduling and directed arboricity in this paper. 
 
We focus on counting the number of  signed colorings. 
Arboricity polynomials were introduced in \cite{breuer2025arboricitypolynomial}. They are similar to but importantly distinct from chromatic polynomials.  Chromatic polynomials record the number of \emph{vertex}-colorings of a graph.  Arboricity polynomials count certain \emph{edge}-colorings of graphs.  Despite this seemingly dual relationship, there is no simple relationship between the classes of counting functions.  

Let $\MA_{M}(k)$ denote the \emph{directed arboricity counting function} of an oriented matroid $M$, which equals the number of proper signed $k$-colorings of edges, to be defined precisely in the next section.  Our first main theorem concerns the form of this function.

\begin{theorem} \label{thm: countingpoly}
    The directed arboricity counting function $\MA_{M}(k)$ is a polynomial with integer coefficients for any oriented matroid $M$. More generally for any scheduling problem of type-$D$, the counting function  is a polynomial with rational coefficients.
\end{theorem} 

The polynomial $\MA_{M}(k)$ does not satisfy a contraction-deletion relation, therefore different techniques must be used to establish Theorem~\ref{thm: countingpoly} than one might expect.  
A key tool we introduce is the set of non-commutative quasisymmetric functions of type-$D$, denoted by $\NCQym^D$. The second main contribution of the paper is to establish  basic principles of $\NCQym^D$, including the following. 
\begin{theorem}
    The set $\NCQym^D$ forms a graded ring. Moreover, there are two natural sets of bases --- the monomial basis and the fundamental basis. 
\end{theorem}
Additionally, we highlight connections between bases of $NCQSym^D$ and cones in the type-$D$ hyperplane arrangement. Using this geometric perspective, we show a sufficient condition for a scheduling problem of type-$D$ to have a partitionable solution set, and therefore its non-commutative quasisymmetric function to have a positive expansion in terms of the fundamental functions in $NCQSym^D$.

We begin by defining directed arboricity and more generally scheduling problems of type-$D$ in Section \ref{sec: directed arbor}. In order to develop tools used in the proof of Theorem \ref{thm: countingpoly}, we study the type-$D$ hyperplane arrangement and the associated ordered set partitions in Section \ref{sec: type D OSP}. We next discuss their algebraic counterparts -- type-$D$ non-commutative quasisymmetric functions -- in Section \ref{sec: ncqsym}. In Section \ref{sec: scheduling function}, we conclude the proof for Theorem \ref{thm: countingpoly}. 
 Additionally, we shift to a geometric focus in Section \ref{sec: partitionability} and discuss the partitionability property for the solution set of scheduling problems in type-$D$. We include more examples of directed arboricity counting functions for certain classes of oriented matroids in Section \ref{sec: examples}.

\section{Directed arboricity \& scheduling problems of type-$D$} \label{sec: directed arbor}
Let $G = (V,E)$ be a directed graph and let $\MC$ be the set of cycles in the underlying undirected graph.  Each cycle $C \in \MC$ can be partitioned into two components $C^+\sqcup C^-$, with two edges in $C$ belonging to the same block if and only if they point in the same direction in the cycle. 
\begin{example} \label{eg: cycle}
    The cycle below gives the partition $\{a,d\} \sqcup \{b,c\}$.
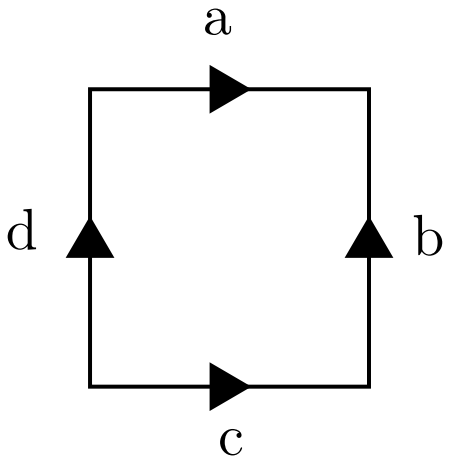
     \begin{center}

\tikzset{every picture/.style={line width=0.75pt}} 

\begin{tikzpicture}[x=0.75pt,y=0.75pt,yscale=-1,xscale=1]

\draw   (267,55.37) -- (337,55.37) -- (337,130) -- (267,130) -- cycle ;
\draw  [fill={rgb, 255:red, 0; green, 0; blue, 0 }  ,fill opacity=1 ] (306.5,55.37) -- (297.5,60.62) -- (297.5,50.12) -- cycle ;
\draw  [fill={rgb, 255:red, 0; green, 0; blue, 0 }  ,fill opacity=1 ] (306.5,130) -- (297.5,135.25) -- (297.5,124.75) -- cycle ;
\draw  [fill={rgb, 255:red, 0; green, 0; blue, 0 }  ,fill opacity=1 ] (337,88.18) -- (342.25,97.18) -- (331.75,97.18) -- cycle ;
\draw  [fill={rgb, 255:red, 0; green, 0; blue, 0 }  ,fill opacity=1 ] (267,88.18) -- (272.25,97.18) -- (261.75,97.18) -- cycle ;

\draw (298.87,38.49) node   [align=left] {a};
\draw (351.87,91.99) node   [align=left] {b};
\draw (302.37,143.99) node   [align=left] {c};
\draw (249.87,90.49) node   [align=left] {d};

\end{tikzpicture}
    \end{center}
\end{example}

More generally, we let $\MC$ be the set of signed circuits of an oriented matroid $M$ on ground set $E$. A function $f: E \rightarrow \ZZ$ is viewed as a \textit{signed edge-coloring}, since each element of $E$ is assigned both a sign and a magnitude. If $\text{ range}(f) \subset [-k,k]$, then $f$ is called a \textit{$k$-coloring}.

\begin{definition}
    A \textit{monochromatic signed circuit} in a signed edge coloring $f$ of $M$ is a circuit $C=C^+\sqcup C^-$ in $\MC$ such that all values in the following set are equal to each other:
    \begin{equation*}
    \{f(e)\, | \, e\in C^+\}\cup\{-f(e) \, | \, e\in C^-\} . \label{eq: badCircuit}
\end{equation*}

   A  signed edge-coloring $f: E \rightarrow \ZZ$ of $M$ is \emph{proper} if it does not contain any monochromatic signed circuits. We refer to the problem of finding such proper signed edge-colorings as \emph{directed arboricity}.
\end{definition}

\begin{example} The left hand side shows a proper signed edge-coloring but the coloring on the right is not. As we traverse the highlighted cycle clockwise, edges with forward direction all have value $-1$ and the edge with reverse direction has value $1$.
    \begin{center}

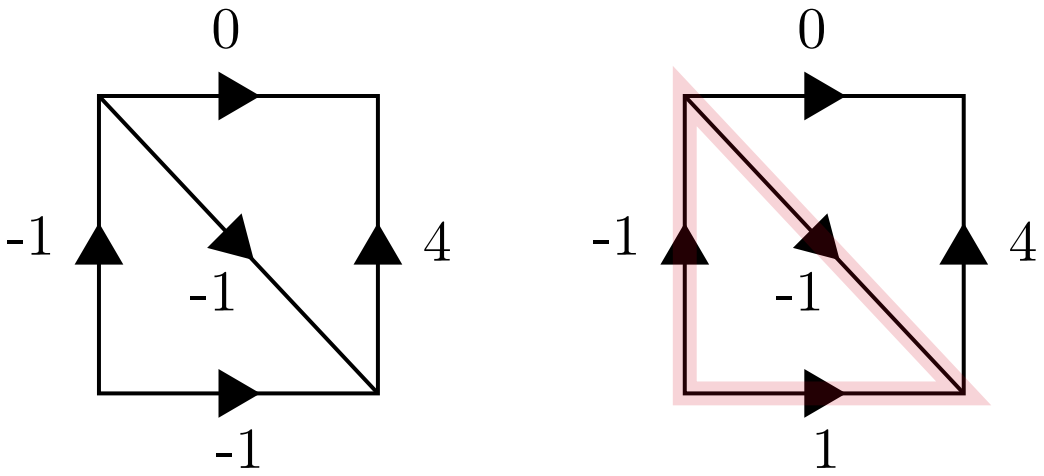
\tikzset{every picture/.style={line width=0.75pt}} 

\begin{tikzpicture}[x=0.75pt,y=0.75pt,yscale=-1,xscale=1]

\draw   (121,48.37) -- (191,48.37) -- (191,123) -- (121,123) -- cycle ;
\draw  [fill={rgb, 255:red, 0; green, 0; blue, 0 }  ,fill opacity=1 ] (160.5,48.37) -- (151.5,53.62) -- (151.5,43.12) -- cycle ;
\draw  [fill={rgb, 255:red, 0; green, 0; blue, 0 }  ,fill opacity=1 ] (160.5,123) -- (151.5,128.25) -- (151.5,117.75) -- cycle ;
\draw  [fill={rgb, 255:red, 0; green, 0; blue, 0 }  ,fill opacity=1 ] (191,81.18) -- (196.25,90.18) -- (185.75,90.18) -- cycle ;
\draw  [fill={rgb, 255:red, 0; green, 0; blue, 0 }  ,fill opacity=1 ] (121,81.18) -- (126.25,90.18) -- (115.75,90.18) -- cycle ;
\draw    (121,48.37) -- (191,123) ;
\draw  [fill={rgb, 255:red, 0; green, 0; blue, 0 }  ,fill opacity=1 ] (159.18,88.87) -- (149.11,86.22) -- (156.53,78.79) -- cycle ;
\draw   (268,48.37) -- (338,48.37) -- (338,123) -- (268,123) -- cycle ;
\draw  [fill={rgb, 255:red, 0; green, 0; blue, 0 }  ,fill opacity=1 ] (307.5,48.37) -- (298.5,53.62) -- (298.5,43.12) -- cycle ;
\draw  [fill={rgb, 255:red, 0; green, 0; blue, 0 }  ,fill opacity=1 ] (307.5,123) -- (298.5,128.25) -- (298.5,117.75) -- cycle ;
\draw  [fill={rgb, 255:red, 0; green, 0; blue, 0 }  ,fill opacity=1 ] (338,81.18) -- (343.25,90.18) -- (332.75,90.18) -- cycle ;
\draw  [fill={rgb, 255:red, 0; green, 0; blue, 0 }  ,fill opacity=1 ] (268,81.18) -- (273.25,90.18) -- (262.75,90.18) -- cycle ;
\draw    (268,48.37) -- (338,123) ;
\draw  [fill={rgb, 255:red, 0; green, 0; blue, 0 }  ,fill opacity=1 ] (306.18,88.87) -- (296.11,86.22) -- (303.53,78.79) -- cycle ;
\draw  [color={rgb, 255:red, 208; green, 2; blue, 27 }  ,draw opacity=0.17 ][line width=4.5]  (268,48.37) -- (338,123) -- (268,123) -- cycle ;

\draw (152.87,31.49) node   [align=left] {$\displaystyle 0$};
\draw (205.87,84.99) node   [align=left] {4};
\draw (156.37,136.99) node   [align=left] {\mbox{-}1};
\draw (103.87,83.49) node   [align=left] {\mbox{-}1};
\draw (149.87,97.49) node   [align=left] {\mbox{-}1};
\draw (299.87,31.49) node   [align=left] {$\displaystyle 0$};
\draw (352.87,84.99) node   [align=left] {4};
\draw (303.37,136.99) node   [align=left] {1};
\draw (250.87,83.49) node   [align=left] {\mbox{-}1};
\draw (296.87,97.49) node   [align=left] {\mbox{-}1};
\end{tikzpicture}
    \end{center}
\end{example}

\begin{remark}
    We highlight that directed arboricity is defined as edge-colorings on directed graphs, which differs from the signed graph colorings in \cite{ZASLAVSKY1982215}. Signed graphs are undirected graphs with each edge labeled by $+$ or $-$, and signed graph colorings refers to vertex colorings on such graphs.
\end{remark}

Directed arboricity on $M$ with $|E|=n$ is an example of a \emph{scheduling problem of type-$D$} on $n$ items, which is a boolean formula $S$ with atomic formulas $\pm x_i \leq \pm x_j$ for $i,j \in [n]$. A \emph{$k$-schedule} solving $S$ is a tuple $(a_i)_{i\in [n]}$ with $a_i \in \ZZ_{[-k,k]}$, such that $S$ evaluated at $x_i = a_i$ is true. Here, $S$ can be viewed as the constraints for scheduling $n$ reversible processes, where $|x_i|$ represents when to run process $i$ and its sign represents whether to run the process $i$ in reverse. 
 
\begin{remark}
    This is the type-$D$ analog of the scheduling problems of type-$A$ in \cite{BK15}. Breuer-Klivans defined scheduling problems over the unsigned atomic formulas $x_i \leq x_j$, defined by hyperplanes from arrangement of type-$A$.
\end{remark}

As a scheduling problem of type-D, directed arboricity can be described by the following boolean formula involving variables $\{x_e \mid e \in E\}$:
    \[\bigwedge_{C=({e_1}, \ldots, {e_m})\in \MC} \neg(\pm x_{e_1}= \cdots= \pm x_{e_m}),\]
    where $x_i$ and $x_j$ have the same sign in the boolean formula corresponding to a cycle $C$ if and only if edges $i$ and $j$ belong to the same block in $C = C^+ \sqcup C^-$.

\begin{example}
    The directed arboricity scheduling problem  for the graph below is described by the boolean formula:
    \begin{center}

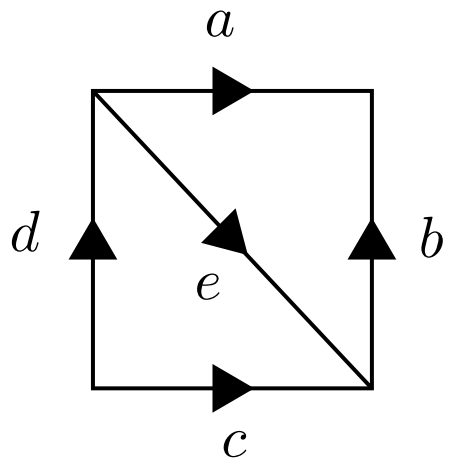
\tikzset{every picture/.style={line width=0.75pt}} 

\begin{tikzpicture}[x=0.75pt,y=0.75pt,yscale=-1,xscale=1]

\draw   (121,48.37) -- (191,48.37) -- (191,123) -- (121,123) -- cycle ;
\draw  [fill={rgb, 255:red, 0; green, 0; blue, 0 }  ,fill opacity=1 ] (160.5,48.37) -- (151.5,53.62) -- (151.5,43.12) -- cycle ;
\draw  [fill={rgb, 255:red, 0; green, 0; blue, 0 }  ,fill opacity=1 ] (160.5,123) -- (151.5,128.25) -- (151.5,117.75) -- cycle ;
\draw  [fill={rgb, 255:red, 0; green, 0; blue, 0 }  ,fill opacity=1 ] (191,81.18) -- (196.25,90.18) -- (185.75,90.18) -- cycle ;
\draw  [fill={rgb, 255:red, 0; green, 0; blue, 0 }  ,fill opacity=1 ] (121,81.18) -- (126.25,90.18) -- (115.75,90.18) -- cycle ;
\draw    (121,48.37) -- (191,123) ;
\draw  [fill={rgb, 255:red, 0; green, 0; blue, 0 }  ,fill opacity=1 ] (159.18,88.87) -- (149.11,86.22) -- (156.53,78.79) -- cycle ;

\draw (152.87,31.49) node   [align=left] {$a$};
\draw (205.87,84.99) node   [align=left] {$b$};
\draw (156.37,136.99) node   [align=left] {$c$};
\draw (103.87,83.49) node   [align=left] {$d$};
\draw (149.87,97.49) node   [align=left] {$e$};
\draw (268,52) node [anchor=north west][inner sep=0.75pt]   [align=left] {$\displaystyle \neg ( x_{a} \ =\ -x_{b} \ =\ -x_{e})$\\$\displaystyle \wedge\neg ( x_{d} \ =\ x_{e} \ =\ -x_{c})$\\$\displaystyle \wedge\neg ( x_{a} \ =\ -x_{b} \ =\ -x_{c} =x_{d})$.};
\end{tikzpicture}

    \end{center}
\end{example}
We are interested in the enumeration of solutions to directed arboricity.
\begin{definition}
    The \textit{directed arboricity counting function} of an oriented matroid $M$ is a function $\MA_M: \NN \rightarrow \NN$ 
    given by
    \[\MA_M(k) = \text{the number of proper signed } k\text{-colorings of } M.\]
    
     More generally, we define the \emph{scheduling counting function} of a type-$D$ scheduling problem $S$ to be  $\chi_S(k)$ given by the $\text{number of } k\text{-schedules solving } S.$ 
\end{definition}

\begin{example} Consider $1$-colorings for the directed graph in Example \ref{eg: cycle}. Each of the four edges can be colored with one of the three colors $\{-1,0,1\}$. However, three of those colorings contain monochromatic signed circuit.
    \begin{center}

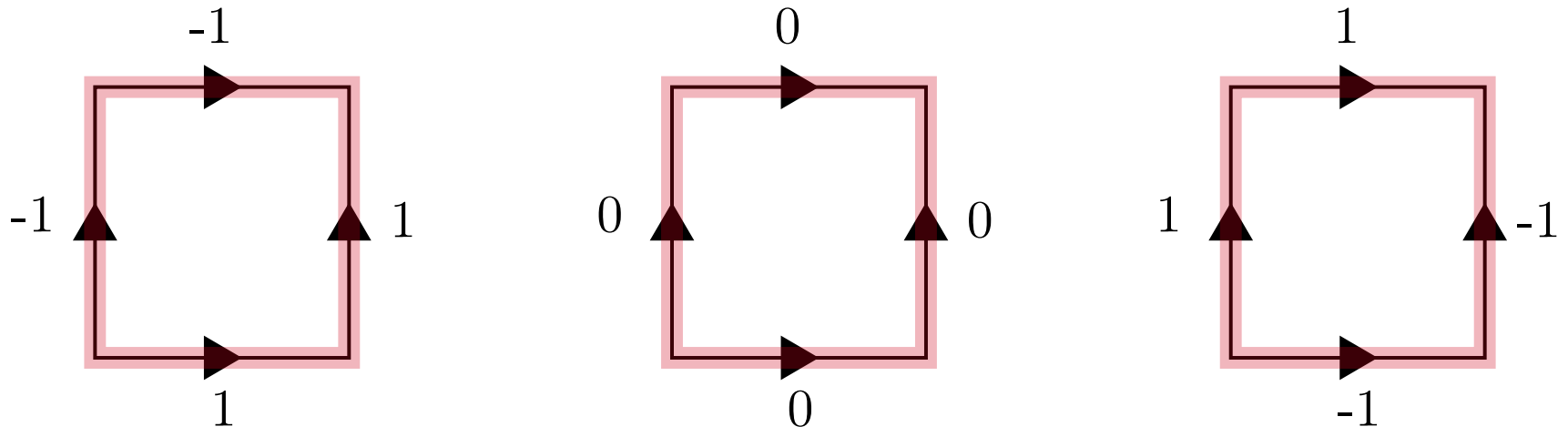
\tikzset{every picture/.style={line width=0.75pt}} 

\begin{tikzpicture}[x=0.75pt,y=0.75pt,yscale=-1,xscale=1]

\draw   (101,42.37) -- (171,42.37) -- (171,117) -- (101,117) -- cycle ;
\draw  [fill={rgb, 255:red, 0; green, 0; blue, 0 }  ,fill opacity=1 ] (140.5,42.37) -- (131.5,47.62) -- (131.5,37.12) -- cycle ;
\draw  [fill={rgb, 255:red, 0; green, 0; blue, 0 }  ,fill opacity=1 ] (140.5,117) -- (131.5,122.25) -- (131.5,111.75) -- cycle ;
\draw  [fill={rgb, 255:red, 0; green, 0; blue, 0 }  ,fill opacity=1 ] (171,75.18) -- (176.25,84.18) -- (165.75,84.18) -- cycle ;
\draw  [fill={rgb, 255:red, 0; green, 0; blue, 0 }  ,fill opacity=1 ] (101,75.18) -- (106.25,84.18) -- (95.75,84.18) -- cycle ;
\draw  [color={rgb, 255:red, 208; green, 2; blue, 27 }  ,draw opacity=0.29 ][line width=4.5]  (101,42.37) -- (171,42.37) -- (171,117) -- (101,117) -- cycle ;
\draw   (260,42.37) -- (330,42.37) -- (330,117) -- (260,117) -- cycle ;
\draw  [fill={rgb, 255:red, 0; green, 0; blue, 0 }  ,fill opacity=1 ] (299.5,42.37) -- (290.5,47.62) -- (290.5,37.12) -- cycle ;
\draw  [fill={rgb, 255:red, 0; green, 0; blue, 0 }  ,fill opacity=1 ] (299.5,117) -- (290.5,122.25) -- (290.5,111.75) -- cycle ;
\draw  [fill={rgb, 255:red, 0; green, 0; blue, 0 }  ,fill opacity=1 ] (330,75.18) -- (335.25,84.18) -- (324.75,84.18) -- cycle ;
\draw  [fill={rgb, 255:red, 0; green, 0; blue, 0 }  ,fill opacity=1 ] (260,75.18) -- (265.25,84.18) -- (254.75,84.18) -- cycle ;
\draw  [color={rgb, 255:red, 208; green, 2; blue, 27 }  ,draw opacity=0.29 ][line width=4.5]  (260,42.37) -- (330,42.37) -- (330,117) -- (260,117) -- cycle ;
\draw   (414,42.37) -- (484,42.37) -- (484,117) -- (414,117) -- cycle ;
\draw  [fill={rgb, 255:red, 0; green, 0; blue, 0 }  ,fill opacity=1 ] (453.5,42.37) -- (444.5,47.62) -- (444.5,37.12) -- cycle ;
\draw  [fill={rgb, 255:red, 0; green, 0; blue, 0 }  ,fill opacity=1 ] (453.5,117) -- (444.5,122.25) -- (444.5,111.75) -- cycle ;
\draw  [fill={rgb, 255:red, 0; green, 0; blue, 0 }  ,fill opacity=1 ] (484,75.18) -- (489.25,84.18) -- (478.75,84.18) -- cycle ;
\draw  [fill={rgb, 255:red, 0; green, 0; blue, 0 }  ,fill opacity=1 ] (414,75.18) -- (419.25,84.18) -- (408.75,84.18) -- cycle ;
\draw  [color={rgb, 255:red, 208; green, 2; blue, 27 }  ,draw opacity=0.29 ][line width=4.5]  (414,42.37) -- (484,42.37) -- (484,117) -- (414,117) -- cycle ;

\draw (132.87,25.49) node   [align=left] {\mbox{-}1};
\draw (185.87,78.99) node   [align=left] {1};
\draw (136.37,130.99) node   [align=left] {1};
\draw (83.87,77.49) node   [align=left] {\mbox{-}1};
\draw (291.87,25.49) node   [align=left] {0};
\draw (344.87,78.99) node   [align=left] {0};
\draw (295.37,130.99) node   [align=left] {0};
\draw (242.87,77.49) node   [align=left] {0};
\draw (445.87,25.49) node   [align=left] {1};
\draw (498.87,78.99) node   [align=left] {\mbox{-}1};
\draw (449.37,130.99) node   [align=left] {\mbox{-}1};
\draw (396.87,77.49) node   [align=left] {1};

\end{tikzpicture}
 
\end{center}
Hence, $\MA_M(1)=3^4-3=78$. More generally for $k$-colorings, $\MA_M(k)=(2k+1)^4-(2k+1)$, which will be discussed in more details in Section \ref{sec: uniform rank n-1}.
\end{example}

Before stating some observations on the directed arboricity function, we recall that reorientation of an oriented matroid is switching the signs of some elements in the ground set in every signed circuit containing them. For the oriented matroid of a directed graph, this can be viewed as switching the direction of the corresponding edges in the graph. We also recall a well-known theorem for graphical matroids. 

\begin{theorem}[Whitney’s 2-Isomorphism Theorem]\cite[Thm.\ 5.3.1]{oxley2006matroid}
The matroid of a graph is invariant under vertex identification, vertex cleaving, and twisting.
\end{theorem}

Here, vertex identification is the operation of identifying two vertices in different connected component of a graph and vertex cleaving is the reverse operation. Note that applying the two operations on a directed graph not only does not change the underlying matroid, it also does not alter the oriented matroid associated with the graph.

If a graph $G$ can be split into two disjoint graphs by cutting at two vertices $u,v$, then the twisting of $G$ about $u,v$ is the operation of first splitting $G$ at $u,v$ to produce two graphs each containing a copy of $u$ and $v$, then respectively identifying the copy of $u, v$ from one graph with the copy of $v,u$ from the other. Hence, twisting a directed graph switches the sign of every edge on one side of twist. This only changes the oriented matroid of the graph by a reorientation.

\begin{proposition}  \label{prop: basicProp}
The directed arboricity function satisfies the following properties.
    \begin{enumerate}[label=(\alph*)]
        \item If a graph $G$ contains no circuits, then $\MA_G(k) = (2k+1)^{|E|}$.
        \item $\MA_M(k)$ is invariant under reorientation of graph or oriented matroid. In particular, $\MA_G(k)$ is invariant under vertex identification, vertex cleaving, and twisting for any directed graph $G$.
        \item $\MA_{G+H}(k) = \MA_G(k)\cdot\MA_H(k)$, where $G+H$ denotes the resultant graph of gluing graphs $G$ and $H$ together at a vertex or the directed sum of two oriented matroid $G$ and $H$ (i.e. disjoint union of sets of signed circuits).
        \item The leading term of $\MA_M(k)$ is $(2k)^{|E|}$ for any oriented matroid $M$ on ground set $E$. \label{prop: leading}
    \end{enumerate}
\end{proposition}

\begin{proof}
\begin{enumerate}[label=(\alph*)]
\item Since $G$ contains no circuit, there is no constraints on the colorings. Hence, every edge can be assigned any color from $[-k,k]$, which is $(2k+1)$ choices per edge. The total number of ways to color all edges $E$ is then $(2k+1)^{|E|}$.
\item Reorienting an edge $e$ in a directed graph results in a change of variable $x_e \rightarrow -x_e$ in the directed arboricity scheduling problem. This only switches the sign of the corresponding coordinate in the solutions but does not affect the number of solutions. Thus, $\MA_M(k)$ is invariant under reorientation. In particular, $\MA_G(k)$ remains unchanged under vertex identification, vertex cleaving, and twisting on a directed graph $G$, since these operations preserve the oriented matroid of $G$ up to an reorientation.
\item Since each circuit of $G+H$ is contained in either $G$ or $H$, a coloring of $G+H$ is proper if and only if it contains no monochromatic signed circuits when restricted to both $G$ and $H$. Hence, $\MA_{G+H}(k)$ enumerates pairs of proper $k$-colorings on $G$ and $H$, which is given by the product $\MA_G(k)\cdot\MA_H(k)$.
\end{enumerate}
\end{proof}

We postpone the proofs for Proposition \ref{prop: basicProp}\ref{prop: leading} and Theorem \ref{thm: countingpoly} to Section \ref{sec: scheduling function}.

\begin{remark} Unlike Tutte polynomials, Theorem \ref{thm: countingpoly} cannot be proved using a contraction-deletion recursion since the recursion is not necessarily satisfied by directed arboricity functions $\MA_M(k)$ as demonstrated by the following example.
    \begin{center}

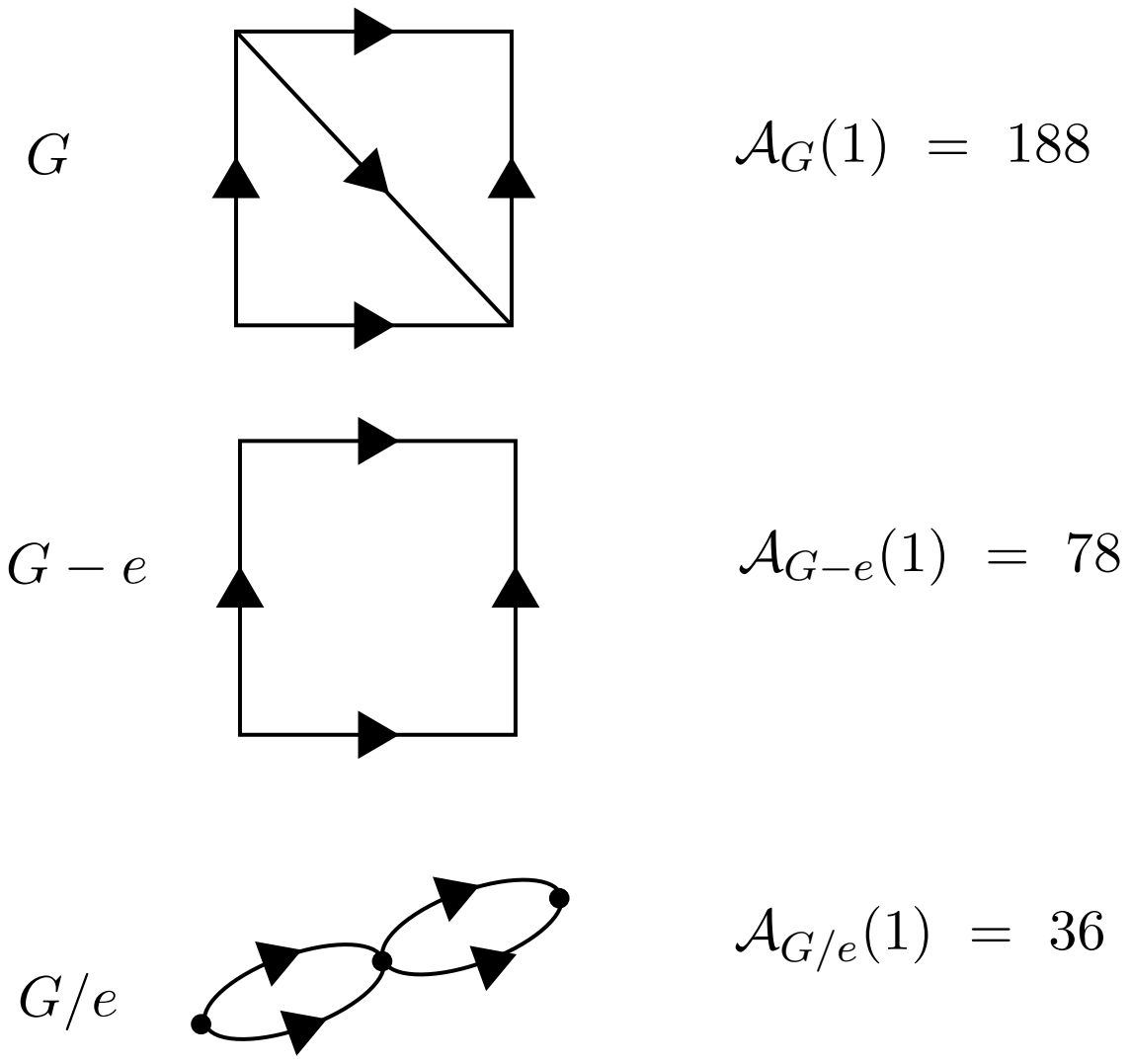
\tikzset{every picture/.style={line width=0.75pt}} 

\begin{tikzpicture}[x=0.75pt,y=0.75pt,yscale=-1,xscale=1]

\draw   (111,35.37) -- (181,35.37) -- (181,110) -- (111,110) -- cycle ;
\draw  [fill={rgb, 255:red, 0; green, 0; blue, 0 }  ,fill opacity=1 ] (150.5,35.37) -- (141.5,40.62) -- (141.5,30.12) -- cycle ;
\draw  [fill={rgb, 255:red, 0; green, 0; blue, 0 }  ,fill opacity=1 ] (150.5,110) -- (141.5,115.25) -- (141.5,104.75) -- cycle ;
\draw  [fill={rgb, 255:red, 0; green, 0; blue, 0 }  ,fill opacity=1 ] (181,68.18) -- (186.25,77.18) -- (175.75,77.18) -- cycle ;
\draw  [fill={rgb, 255:red, 0; green, 0; blue, 0 }  ,fill opacity=1 ] (111,68.18) -- (116.25,77.18) -- (105.75,77.18) -- cycle ;
\draw    (111,35.37) -- (181,110) ;
\draw  [fill={rgb, 255:red, 0; green, 0; blue, 0 }  ,fill opacity=1 ] (149.18,75.87) -- (139.11,73.22) -- (146.53,65.79) -- cycle ;
\draw   (112,139.37) -- (182,139.37) -- (182,214) -- (112,214) -- cycle ;
\draw  [fill={rgb, 255:red, 0; green, 0; blue, 0 }  ,fill opacity=1 ] (151.5,139.37) -- (142.5,144.62) -- (142.5,134.12) -- cycle ;
\draw  [fill={rgb, 255:red, 0; green, 0; blue, 0 }  ,fill opacity=1 ] (151.5,214) -- (142.5,219.25) -- (142.5,208.75) -- cycle ;
\draw  [fill={rgb, 255:red, 0; green, 0; blue, 0 }  ,fill opacity=1 ] (182,172.18) -- (187.25,181.18) -- (176.75,181.18) -- cycle ;
\draw  [fill={rgb, 255:red, 0; green, 0; blue, 0 }  ,fill opacity=1 ] (112,172.18) -- (117.25,181.18) -- (106.75,181.18) -- cycle ;
\draw   (148.36,271.08) .. controls (150.12,275.93) and (141.45,283.53) .. (128.98,288.07) .. controls (116.51,292.61) and (104.97,292.36) .. (103.21,287.52) .. controls (101.44,282.68) and (110.12,275.07) .. (122.59,270.53) .. controls (135.06,265.99) and (146.6,266.24) .. (148.36,271.08) -- cycle ;
\draw   (193.52,254.65) .. controls (195.28,259.49) and (186.6,267.1) .. (174.13,271.64) .. controls (161.66,276.17) and (150.12,275.93) .. (148.36,271.08) .. controls (146.6,266.24) and (155.28,258.64) .. (167.75,254.1) .. controls (180.22,249.56) and (191.75,249.81) .. (193.52,254.65) -- cycle ;
\draw  [fill={rgb, 255:red, 0; green, 0; blue, 0 }  ,fill opacity=1 ] (126.82,268.99) -- (120.16,277.01) -- (116.57,267.14) -- cycle ;
\draw  [fill={rgb, 255:red, 0; green, 0; blue, 0 }  ,fill opacity=1 ] (171.98,252.56) -- (165.31,260.57) -- (161.72,250.7) -- cycle ;
\draw  [fill={rgb, 255:red, 0; green, 0; blue, 0 }  ,fill opacity=1 ] (133.2,286.53) -- (126.54,294.54) -- (122.95,284.68) -- cycle ;
\draw  [fill={rgb, 255:red, 0; green, 0; blue, 0 }  ,fill opacity=1 ] (181.36,270.1) -- (174.7,278.11) -- (171.11,268.24) -- cycle ;
\draw  [fill={rgb, 255:red, 0; green, 0; blue, 0 }  ,fill opacity=1 ] (100.03,287.52) .. controls (100.03,286.37) and (100.97,285.43) .. (102.12,285.43) .. controls (103.27,285.43) and (104.21,286.37) .. (104.21,287.52) .. controls (104.21,288.67) and (103.27,289.61) .. (102.12,289.61) .. controls (100.97,289.61) and (100.03,288.67) .. (100.03,287.52) -- cycle ;
\draw  [fill={rgb, 255:red, 0; green, 0; blue, 0 }  ,fill opacity=1 ] (146.03,271.52) .. controls (146.03,270.37) and (146.97,269.43) .. (148.12,269.43) .. controls (149.27,269.43) and (150.21,270.37) .. (150.21,271.52) .. controls (150.21,272.67) and (149.27,273.61) .. (148.12,273.61) .. controls (146.97,273.61) and (146.03,272.67) .. (146.03,271.52) -- cycle ;
\draw  [fill={rgb, 255:red, 0; green, 0; blue, 0 }  ,fill opacity=1 ] (191.03,255.52) .. controls (191.03,254.37) and (191.97,253.43) .. (193.12,253.43) .. controls (194.27,253.43) and (195.21,254.37) .. (195.21,255.52) .. controls (195.21,256.67) and (194.27,257.61) .. (193.12,257.61) .. controls (191.97,257.61) and (191.03,256.67) .. (191.03,255.52) -- cycle ;

\draw (56,60) node [anchor=north west][inner sep=0.75pt]   [align=left] {$\displaystyle G$};
\draw (236,56) node [anchor=north west][inner sep=0.75pt]   [align=left] {$\displaystyle \MA_{G}( 1) \ =\ 188$};
\draw (51,164) node [anchor=north west][inner sep=0.75pt]   [align=left] {$\displaystyle G-e$};
\draw (237,160) node [anchor=north west][inner sep=0.75pt]   [align=left] {$\displaystyle \MA_{G-e}( 1) \ =\ 78$};
\draw (54,273) node [anchor=north west][inner sep=0.75pt]   [align=left] {$\displaystyle G/e$};
\draw (236,256) node [anchor=north west][inner sep=0.75pt]   [align=left] {$\displaystyle \MA_{G/e}( 1) \ =\ 36$};
\end{tikzpicture}

     \end{center}

\vspace{5mm}

     We note that $188 \neq 78-36$, which does not satisfy the contraction-deletion recursion. This is not surprising since graphs with more edges tend to have more proper edge-colorings, in contrast to vertex colorings. As a consequence, Theorem \ref{thm: countingpoly} cannot be proved using a contraction-deletion recursion. Instead, we utilize tools from the hyperplane arrangement of type-$D$ in the subsequent sections.
\end{remark}

\section{Type-$D$ hyperplane arrangements and ordered set partitions} \label{sec: type D OSP}

In this section we consider a geometric perspective on scheduling.   
Each atomic formula $\pm x_i \leq \pm x_j$ in a scheduling problem of type-$D$ can be seen to specify which side of a hyperplane solutions lie on.

\begin{definition}
    The \textit{hyperplane arrangement of type-$D$ }in $\RR^n$ consists of hyperplanes
        \[\{x_i= \pm x_j \mid i\neq j \in [n]\}.\]
        The intersection of this hyperplane arrangement with the unit sphere $S^{n-1}$ is called \textit{the Coxeter complex of type-$D$}, denoted by $\Cox_{D_n}$.
        \end{definition}
    Next we describe the face lattice  of $\Cox_{D_n}$. Each face is indexed by a \textit{type-$D$ ordered set partition} as defined below. First however, we discuss the 
 type-$B$ case from \cite[Sec.\ 6.7]{AguiarMahajan2017}, since it is used to establish the type-$D$ case.  The type-$B$ hyperplane arrangement is equal to the type-$D$ arrangement union with the coordinate hyperplanes. 

\begin{definition}
    An \emph{ordered set partition (OSP) of type-$B_n$} is an ordered set partition \[\Phi_0\sqcup\Phi_1\sqcup \cdots\sqcup \Phi_\ell = [n],\] 
    with $\Phi_i \neq \emptyset$ and each element in $\Phi_i$ carrying the additional information of a sign $+$ or $-$ for $1 \leq i \leq \ell$. (Note that elements in the same $\Phi_i$ do not necessarily have the same sign, and $\Phi_0$ is allowed to be empty.)
    We call $\ell$ the \textit{length} of $\Phi$ and denote each type-$B$ OSP $\Phi$ as $0 \Phi_0|\Phi_1| \cdots| \Phi_\ell$ with signs on the top of each element. 
    \end{definition}

    We describe the poset structure on type-$B$ ordered set partitions naturally induced by containment of faces in the Coxeter complex. 
    The covering relation  of the poset is given by merging two  blocks of the partitions in one of the following ways: 
    \begin{itemize}
        \item Merge $\Phi_0 \sqcup \Phi_1$ and forget the signs of all elements in $\Phi_1$. 
        \item Merge $\Phi_i \sqcup \Phi_{i+1}$ and do not change the sign of any element.
    \end{itemize}
  
    \begin{example}
        For type-$B_2$, the poset of ordered set partitions has $8$ maximal elements corresponding to maximal chambers and $1$ minimal element $012$ corresponding to the origin, as shown in the hyperplane arrangement below.

   \begin{figure}[h]
       \centering
\tikzset{every picture/.style={line width=0.75pt}} 
\begin{tikzpicture}[x=0.75pt,y=0.75pt,yscale=-1,xscale=1]

\draw    (126,162.59) -- (335.17,162.59) ;
\draw    (230.59,58) -- (230.59,267.17) ;
\draw    (230.59,58) -- (230.59,267.17) ;
\draw    (305.17,87.73) -- (157.17,236.06) ;
\draw    (159.17,86.06) -- (304.17,241.06) ;
\draw  [color={rgb, 255:red, 65; green, 117; blue, 5 }  ,draw opacity=1 ][fill={rgb, 255:red, 65; green, 117; blue, 5 }  ,fill opacity=1 ] (226.21,163.56) .. controls (226.21,160.54) and (228.65,158.09) .. (231.67,158.09) .. controls (234.69,158.09) and (237.14,160.54) .. (237.14,163.56) .. controls (237.14,166.58) and (234.69,169.03) .. (231.67,169.03) .. controls (228.65,169.03) and (226.21,166.58) .. (226.21,163.56) -- cycle ;

\draw (235,75) node [anchor=north west][inner sep=0.75pt] [color={rgb, 255:red, 37; green, 91; blue, 156 }  ,opacity=1 ]   [align=left] {$ 0 \, |\stackrel{+}{1} |\stackrel{+}{2}$};
\draw (275,117) node [anchor=north west][inner sep=0.75pt]  [color={rgb, 255:red, 37; green, 91; blue, 156 }  ,opacity=1 ] [align=left] {$ 0 \, |\stackrel{+}{2} |\stackrel{+}{1}$};
\draw (275,182) node [anchor=north west][inner sep=0.75pt]  [color={rgb, 255:red, 37; green, 91; blue, 156 }  ,opacity=1 ] [align=left] {$ 0 \, |\stackrel{-}{2} |\stackrel{+}{1}$};
\draw (240,220) node [anchor=north west][inner sep=0.75pt]  [color={rgb, 255:red, 37; green, 91; blue, 156 }  ,opacity=1 ] [align=left] {$ 0 \, |\stackrel{+}{1} |\stackrel{-}{2}$};
\draw (179,220) node [anchor=north west][inner sep=0.75pt]  [color={rgb, 255:red, 37; green, 91; blue, 156 }  ,opacity=1 ] [align=left] {$ 0 \, |\stackrel{-}{1} |\stackrel{-}{2}$};
\draw (140,173) node [anchor=north west][inner sep=0.75pt]  [color={rgb, 255:red, 37; green, 91; blue, 156 }  ,opacity=1 ] [align=left] {$ 0 \,|\stackrel{-}{2} |\stackrel{-}{1}$};
\draw (140,125) node [anchor=north west][inner sep=0.75pt]  [color={rgb, 255:red, 37; green, 91; blue, 156 }  ,opacity=1 ] [align=left] {$ 0 \,|\stackrel{+}{2} |\stackrel{-}{1}$};
\draw (174,75) node [anchor=north west][inner sep=0.75pt]  [color={rgb, 255:red, 37; green, 91; blue, 156 }  ,opacity=1 ] [align=left] {$ 0 \,|\stackrel{-}{1} |\stackrel{+}{2}$};
\draw (295,75) node [anchor=north west][inner sep=0.75pt]  [color={rgb, 255:red, 0; green, 0; blue, 0 }  ,opacity=1 ,rotate=-317.86] [align=left]{$\scriptsize{ 0 \,|\stackrel{+}{1}\stackrel{+}{2}}$};
\draw (340,145) node [anchor=north west][inner sep=0.75pt]   [align=left] {$ \scriptsize{02 \,|\stackrel{+}{1}}$};

\end{tikzpicture}
 \caption{Type-$B_2$ hyperplane arrangement \cite[Sec.\ 6.7.6]{AguiarMahajan2017}.}
    \label{fig: B_2}
        \end{figure}
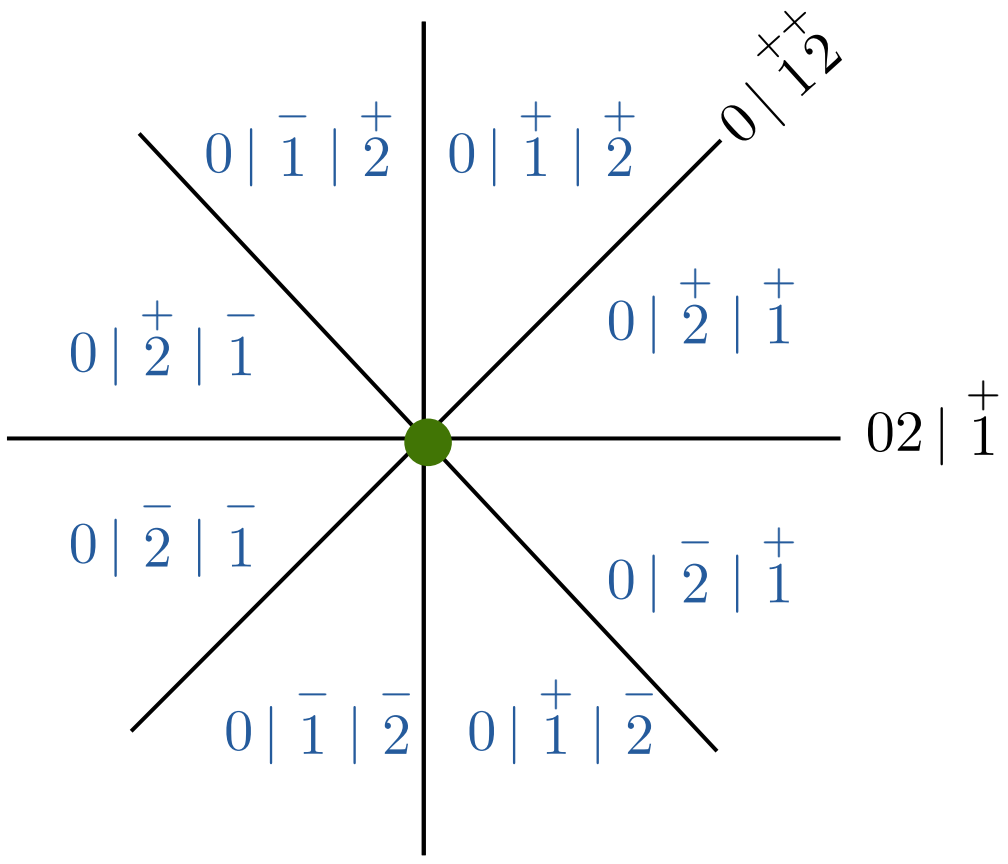

        Each maximal element covers $2$ elements. For example, The OSP $ 0 \, |\stackrel{+}{2} |\stackrel{+}{1}$ covers $ 0 \, |\stackrel{+}{1} \stackrel{+}{2}$ and $ 0{2} |\stackrel{+}{1}$. The order ideal generated by $ 0 \,|\stackrel{+}{2} |\stackrel{+}{1}$ is:

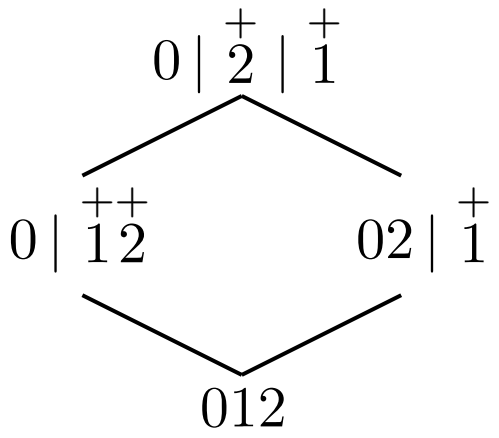
\begin{center}
\tikzset{every picture/.style={line width=0.75pt}} 

\begin{tikzpicture}[x=0.75pt,y=0.75pt,yscale=-1,xscale=1]

\draw    (265,60) -- (225,80) ;
\draw    (265,60) -- (305,80) ;

\draw    (265,130) -- (305,110) ;
\draw    (265,130) -- (225,110) ;

\draw (241,35) node [anchor=north west][inner sep=0.75pt]   [align=left] {$ 0 \,|\stackrel{+}{2} |\stackrel{+}{1}$};
\draw (205,80) node [anchor=north west][inner sep=0.75pt]   [align=left] {$ 0 \, |\stackrel{+}{1}\stackrel{+}{2}$};
\draw (292.17,80) node [anchor=north west][inner sep=0.75pt]   [align=left] {$02 \,|\stackrel{+}{1}$};
\draw (253,132) node [anchor=north west][inner sep=0.75pt]   [align=left] {012};

\end{tikzpicture}
\end{center}
    \end{example}

     One can obtain the hyperplane arrangement of type-$D$ by removing the coordinate hyperplanes from the type-$B$ arrangement, which merges faces around axes in the face lattice. 

      \begin{example}
          The hyperplane arrangement of type-$D_2$ is:
                 \begin{figure}[h]
                     \centering
                
\tikzset{every picture/.style={line width=0.75pt}} 
\begin{tikzpicture}[x=0.75pt,y=0.75pt,yscale=-0.8,xscale=0.8]

\draw    (305.17,87.73) -- (157.17,236.06) ;
\draw    (159.17,86.06) -- (304.17,241.06) ;
\draw  [color={rgb, 255:red, 65; green, 117; blue, 5 }  ,draw opacity=1 ][fill={rgb, 255:red, 65; green, 117; blue, 5 }  ,fill opacity=1 ] (226.21,163.56) .. controls (226.21,160.54) and (228.65,158.09) .. (231.67,158.09) .. controls (234.69,158.09) and (237.14,160.54) .. (237.14,163.56) .. controls (237.14,166.58) and (234.69,169.03) .. (231.67,169.03) .. controls (228.65,169.03) and (226.21,166.58) .. (226.21,163.56) -- cycle ;

\draw (210,75) node [anchor=north west][inner sep=0.75pt] [color={rgb, 255:red, 37; green, 91; blue, 156 }  ,opacity=1 ]   [align=left] {$ 0\ \brokenvert\stackrel{\pm}{1} |\stackrel{+}{2}$};
\draw (275,150) node [anchor=north west][inner sep=0.75pt]  [color={rgb, 255:red, 37; green, 91; blue, 156 }  ,opacity=1 ] [align=left] {$ 0\ \brokenvert\stackrel{\pm}{2} |\stackrel{+}{1}$};
\draw (210,220) node [anchor=north west][inner sep=0.75pt]  [color={rgb, 255:red, 37; green, 91; blue, 156 }  ,opacity=1 ] [align=left] {$ 0\ \brokenvert\stackrel{\pm}{1} |\stackrel{-}{2}$};

\draw (140,150) node [anchor=north west][inner sep=0.75pt]  [color={rgb, 255:red, 37; green, 91; blue, 156 }  ,opacity=1 ] [align=left] {$ 0\ \brokenvert\stackrel{\pm}{2} |\stackrel{-}{1}$};

\draw (295,75) node [anchor=north west][inner sep=0.75pt]  [color={rgb, 255:red, 0; green, 0; blue, 0 }  ,opacity=1 ,rotate=-317.86] [align=left]{$\scriptsize{ 0 \,|\stackrel{+}{1}\stackrel{+}{2}}$};

\draw (320,230) node [anchor=north west][inner sep=0.75pt]  [color={rgb, 255:red, 0; green, 0; blue, 0 }  ,opacity=1 ,rotate=310] [align=left]{$\scriptsize{ 0 \, |\stackrel{+}{1}\stackrel{-}{2}}$};

\end{tikzpicture}
\caption{The hyperplane arrangement with some cones labeled by OSPs in type-$D_2$.}\label{fig: D_2}
    \end{figure}
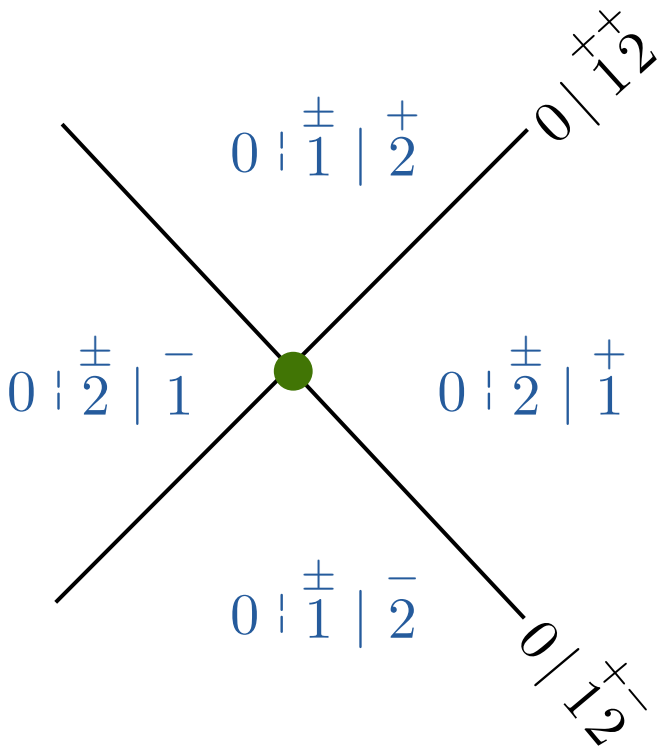
 
      \end{example}

    In the type-$B$ arrangement, the coordinate hyperplanes correspond to  OSPs $\Phi$ with $|\Phi_0| = 1$. Faces adjacent to axes correspond to OSPs satisfying $|\Phi_0|=0$ and $|\Phi_1|=1$. Merging theses faces to obtain the type-$D$ arrangements is equivalent to identifying their OPSs in the poset.

\begin{definition}
    The set of \emph{ordered set partitions of type-$D_n$} consists of OSPs of type-$B_n$, with triples of OSPs of the following forms identified together
    \[0|\stackrel{+}{a}|\Phi_2|\cdots|\Phi_\ell \quad \sim \quad 0|\stackrel{-}{a}|\Phi_2| \cdots|\Phi_\ell \quad \sim \quad 0a|\Phi_2| \cdots|\Phi_\ell\ ,\]
    for any $a \in [n]$.
     
    After the identification, we denote the new element by
    $0 \ \brokenvert\stackrel{\pm}{a}|\Phi_2|\cdots|\Phi_\ell$.
    
     As before, we consider the poset structure $P^D_n$ on type-$D$ ordered set partitions given by containment of faces in $\Cox_{D_n}$. The covering relation is again given by merging some $\Phi_i$ with $\Phi_{i+1}$, except if $|\Phi_0|=0$ and $|\Phi_1|=1$. In this case,  let $\Phi =  0 \ \brokenvert\stackrel{\pm}{a}|\Phi_2|\cdots|\Phi_\ell$. Then, the broken line cannot be removed. Instead, $\Phi$ covers the following type-$D$ OSPs
    \[0 \ |\stackrel{+}{a}\sqcup\ \Phi_2|\cdots|\Phi_\ell \quad \quad 
    0 \ |\stackrel{-}{a}\sqcup\ \Phi_2|\cdots|\Phi_\ell \quad \quad 0 \ \brokenvert\stackrel{\pm}{a}|\cdots|\Phi_i \sqcup\Phi_{i+1}|\cdots |\Phi_\ell  \text{ for } i \geq 2.\]
    \end{definition}

\begin{example}
    Figure~\ref{fig:D3} shows the Coxeter complex of type-$D_3$ with selected cones labeled.

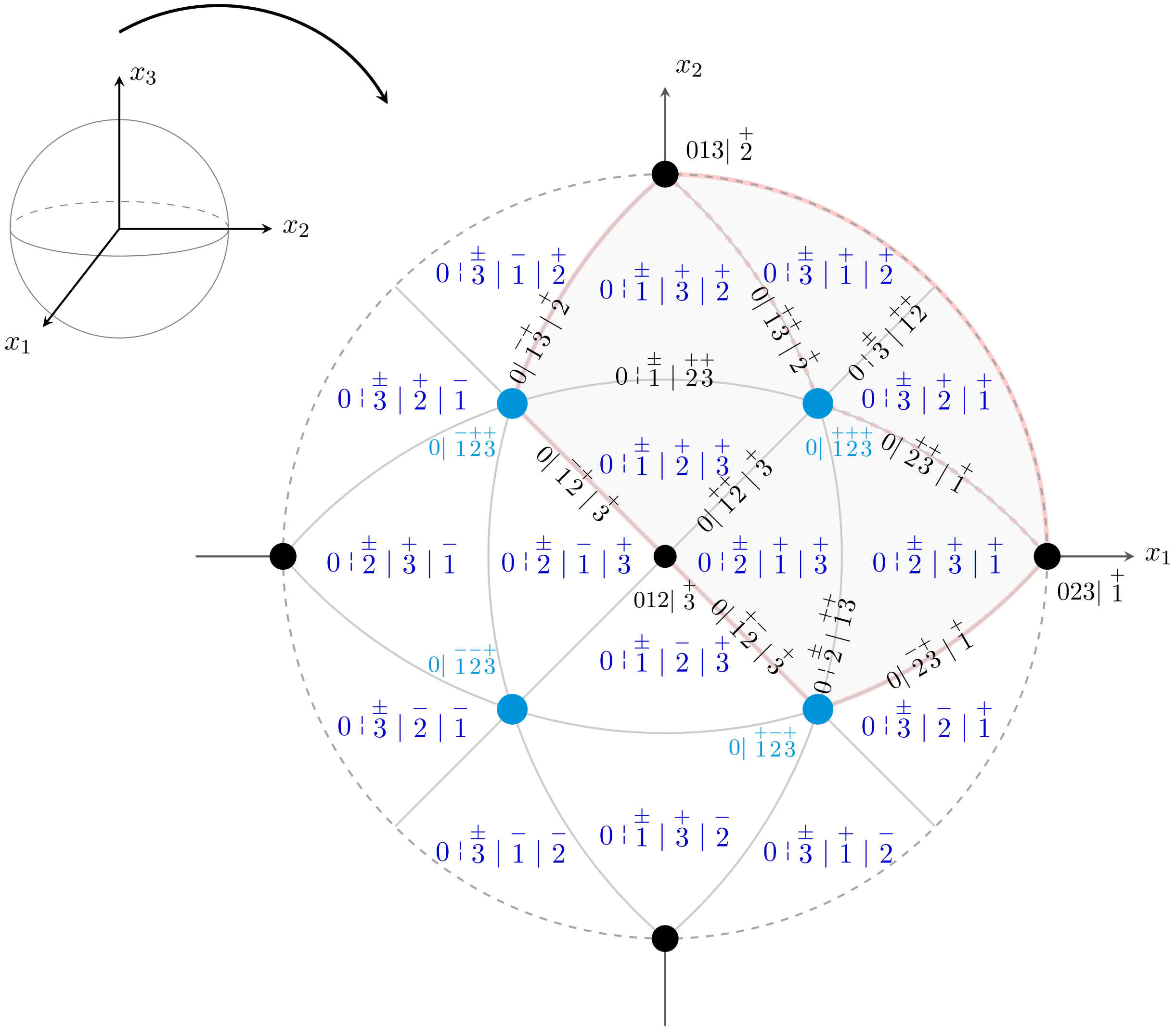
\begin{figure}[h]
        \centering
    \begin{tikzpicture}[scale=1.5, >=stealth]
    \draw[black, very thick, ->] (-5, 4.8) arc [start angle=120, end angle=30, radius=1.8];
    \begin{scope}[shift={(-5,3)}]
    \draw[gray, thin] (0,0) circle (1cm);
    
    \draw[gray, thin] (-1,0) arc (180:360:1cm and 0.25cm);
    \draw[gray, thin, dashed] (1,0) arc (0:180:1cm and 0.25cm);
    
    \draw[->, thick] (0,0) -- (-0.7,-0.9) node[below left] {$x_1$};
    
    \draw[->, thick] (0,0) -- (1.4,0) node[right] {$x_2$};
    
    \draw[->, thick] (0,0) -- (0,1.4) node[right] {$x_3$};
    \end{scope}
    
    \fill[lightgray!10] (0, 3.5) arc [start angle=130.36, end angle=162.25, radius=4.5935]-- (-1.4, 1.4) -- (0, 0) -- (1.4, -1.4) arc [start angle=287.75, end angle=319.64, radius=4.5935]--(3.5,0) arc [start angle=0, end angle=90, radius=3.5];

    \draw[red!20, line width=1.8pt] (0, 3.5) arc [start angle=130.36, end angle=162.25, radius=4.5935];
    \draw[red!20, line width=1.8pt] (-1.4, 1.4) -- (0, 0);
    \draw[red!20, line width=1.8pt] (0, 0) -- (1.4, -1.4);
    \draw[red!20, line width=1.8pt] (1.4, -1.4) arc [start angle=287.75, end angle=319.64, radius=4.5935];

    \draw[red!20, line width=1.8pt] (3.5, 0) arc [start angle=0, end angle=90, radius=3.5];
    \draw[red!20, line width=1.8pt, dashed] (3.5, 0) arc [start angle=40.36, end angle=72.25, radius=4.5935];
    \draw[red!20, line width=1.8pt, dashed] (1.4, 1.4) arc [start angle=17.75, end angle=49.64, radius=4.5935];
    
   \DOSP
    
\end{tikzpicture}
        \caption{Coxeter complex of type-$D_3$ in bird's eye view, with cone labels added to the figure from \cite[Sec.\ 6.8.2]{AguiarMahajan2017}.}
        \label{fig:D3}
    \end{figure}
    \end{example}

    Each type-$D$ OSP corresponds to an open cone in the hyperplane arrangement of type-$D$:
   \begin{align*}
        C(\Phi) = \{(x_1, \ldots, x_n) &\in \RR^n : \
            0=x_{i_{0,1}}=\cdots = x_{i_{0,|\Phi_0|}}\leq
            |x_{i_{1,1}}|=\cdots = |x_{i_{1,|\Phi_1|}}|<\cdots\\
            & \cdots < |x_{i_{\ell,1}}|=\cdots = |x_{i_{\ell,|\Phi_\ell|}}|, \text{ and each $x_i$ agrees with the sign of $i$ in $\Phi$}\}.
            \end{align*}
    \begin{example}
        In the hyperplane arrangement of type-$D_2$,
        \[C(0\ \brokenvert\stackrel{\pm}{2} |\stackrel{+}{1}) = \{(x_1, x_2) \in \ZZ^n : \ 0 \leq |x_2| < |x_1| \text{ and } x_1>0 \}\]
    \end{example}
    \begin{proposition}
        The number of cones of type-$D_n$ is
        \[\sum_{m=0}^{n} {n \choose m} 2^m{B}(m) - 2^{n}nB(n-1),\]
        where $B(n)=\sum_{k=0}^n k!\stirlingII{n}{k}$ is the $n$th bell number and $\stirlingII{n}{k} = \sum_{i=0}^k\frac{(-1)^{k-i}i^n}{(k-i)!i!}$ is the Stirling number of the second kind. The number of maximal dimensional cones is $2^{n-1}n!$.
    \end{proposition}

    \begin{proof}
        It is well-known that the number of ordered set partitions of $[n]$ is the $n$th bell number $B(n)$.

        For type-$B$ ordered set partitions with $m$ nonzero values, we first choose which $m$ out of the $n$ variables to be nonzero, and then there are $2^m$ ways to place signs on them. Hence, the number of signed ordered set partition of $[n]$ is
        \[\sum_{m=0}^n {n \choose m} 2^mB(m).\]

        For type-$D$, triples of type-$B$ OSPs are identified together. It suffices to remove the duplicates, which are of the form $|\Phi_0| = 0$ and $|\Phi_1| = 1$. There are $n$ ways to choose the number in $\Phi_1$, followed by $B(n-1)$ ways to divide $n-1$ additional numbers into an OSP. After adding signs, there are $2^{n}nB(n-1)$ type-$B$ OSPs with $|\Phi_0| = 0$ and $|\Phi_1| = 1$.
    \end{proof}
   
\section{Non-commutative type-$D$ quasisymmetric functions $\NCQym^D$} \label{sec: ncqsym}

In type-$A$, non-commutative quasisymmetric functions were studied in \cite{BERGERON_2009}, including their monomial and fundamental bases. In this section, we introduce the ring of non-commutative type-$D$ quasisymmetric functions and demonstrate how its various specializations can be used for scheduling problems of type-$D$. 

Let $\RR[[x_k : k \in \ZZ]]$ denote the ring of formal non-commutative power series, in which multiplication of variables is non-commutative. For each point $p=(p_1, p_2, \ldots, p_n) \in \ZZ^n$, let $x_p$ denote the degree-$n$ monomial
$x_{p_1}x_{p_2}\cdots x_{p_n} \in \RR[[x_k : k \in \ZZ]]$.

\begin{definition}
A \emph{non-commutative quasisymmetric function of type-$D_n$} is a homogeneous degree-$n$ function $f \in \RR[[x_k : k \in \ZZ]]$ such that for any open cone $C(\Phi)$ in the hyperplane arrangement of type-$D_n$, the coefficients of $x_p$ and $x_q$ in $f$ are equal for any $p,q \in C(\Phi) \cap \ZZ^n$. Let the set of such functions be denoted by $NCQSym_n^D$.
\end{definition}

There are two natural choices of bases for $NCQSym_n^D$ as a $\RR$-algebra, motivated by open and half-open cones of the type-$D_n$ hyperplane arrangements respectively.

\subsection{The monomial basis}
By considering lattice points in each open cone $C(\Phi)$ of the type-$D_n$, we define the monomial basis for $NCQSym_n^D$.
\begin{definition}
    For each type-$D_n$ OSP $\Phi$,  the \emph{monomial non-commutative quasisymmetric function} for $\Phi$ is
    \[\MM_\Phi = \sum_{p \in C(\Phi)\cap \ZZ^n} x_p.\]
\end{definition}

\begin{proposition}
    The set $\{\MM_\Phi \mid \Phi \text{ type }D \text{ OSP of }[n]\}$ form a basis for the $\RR$-algebra $NCQSym_n^D$, which we shall refer to as the \textit{monomial basis}.
\end{proposition}

\begin{proof}
    For any function in $NCQSym_n^D$, since its coefficient for any $x_p$ is constant across all $p \in C(\Phi) \cap \ZZ^n$ for each $\Phi$, the function can be written as a $\RR$-linear span of monomial non-commutative quasisymmetric functions. Moreover, the set of monomial functions are linearly independent since the open cones of type-$D_n$ partitions $\ZZ^n$
    \[\ZZ^n = \bigsqcup_{\Phi} C(\Phi).\]
    Hence, each monomial $x_p$ for $p \in \ZZ^n$ appears in $\MM_\Phi$ for exactly one $\Phi$.
\end{proof}

      If the variables are allowed to commute in $\MM_\Phi$, we recover the corresponding quasisymmetric function of type-$D_n$. Let $QSym_n^D$ denote the image of $NCQSym_n^D$ after allowing all variables to commute. Thus, there is a surjective map $\rho: NCQSym_n^D \rightarrow QSym_n^D$.

    Images of $\MM_\Phi$ under $\rho$ induce a basis for $QSym_n^D$. This basis is indexed by\emph{ type-$D$ compositions of $[n]$}, which we define as follows. A \emph{type-$D_n$ composition} is a tuple of nonnegative integers \[\alpha = (\alpha_0, \alpha_1^+, \alpha_1^-, \alpha_2^+, \alpha_2^-, \cdots, \alpha_\ell^+, \alpha_\ell^-)\]  summing to $n$, with $\alpha_0 \neq 1$ and $\alpha_i^+ + \alpha_i^- >0$ for $1 \leq i\leq \ell$ satisfying: 
    \[\text{if } \alpha_0 = 0 \text{ and } \alpha_1^+ + \alpha_1^- = 1,\text{ then }\alpha_1^- = 0.\]

   For a type-$D_n$ composition $\alpha$, let $M_\alpha$ be a formal commutative power series given by:
     \[M_\alpha= \begin{cases}
         \sum_{|i_1| < i_2< \cdots < i_\ell}x_{i_1}x_{i_2}^{\alpha_2^+}x_{-i_2}^{\alpha_2^-}\cdots x_{i_\ell}^{\alpha_\ell^+}x_{-i_\ell^+}^{\alpha_\ell^-}, & \text{if } \alpha_0=0 \text{ and } \alpha_1^+ + \alpha^-_1=1\\
         \sum_{0<i_1< i_2< \cdots < i_\ell} x_0^{\alpha_0}x_{i_1}^{\alpha_1^+}x_{-i_1}^{\alpha_1^-}\cdots x_{i_\ell}^{\alpha_\ell^+}x_{-i_\ell}^{\alpha_\ell^-}, & \text{otherwise.} 
     \end{cases}\]

    Then, $\{M_\alpha \ | \ \text{type-$D$ composition }\alpha \text{ of }[n]\}$ is a basis for $QSym_n^D$. For a type-$D_n$ OSP $\Phi$, let $\Phi_i^+,\Phi_i^-$ denote subsets of $\Phi_i$ consisting of elements with the respective signs. Explicitly, the image $\rho(\MM_\Phi)$ equals $M_{\alpha(\Phi)}$ with type-$D_n$ composition $\alpha(\Phi)$ defined as:
    \[\alpha(\Phi) = \begin{cases}
         (0,1,0,|\Phi_2^+|, |\Phi_2^-|, \ldots, |\Phi_\ell^+|, |\Phi_\ell^-|), & \text{if }|\Phi_0|=0 \text{ and } |\Phi_1|=1\\
         (|\Phi_0|, |\Phi_1^+|, |\Phi_1^-|,|\Phi_2^+|, |\Phi_2^-|, \ldots, |\Phi_\ell^+|, |\Phi_\ell^-|), & \text{otherwise.}
     \end{cases}\]

    \begin{remark}
    Note that our definition of type-$D_n$ quasisymmetric functions is broader than that used in \cite[Sec.\ 4.3]{Huang16}. Suppose we restrict to cones in the type-$D_n$ hyperplane arrangement consisting of points where at most one coordinate is negative and such negative coordinate must attain the smallest absolute value among all coordinates. Then, the subset of $QSym_n^D$ corresponding to these cones is equivalent to the definition of type-$D_n$ quasisymmetric functions in \cite[Sec.\ 4.3]{Huang16}. Such cones are located in the shaded regions in Figure \ref{fig:D3}, which are bounded by $x_j\geq -x_i$ for all $i,j$. 
    \end{remark}

     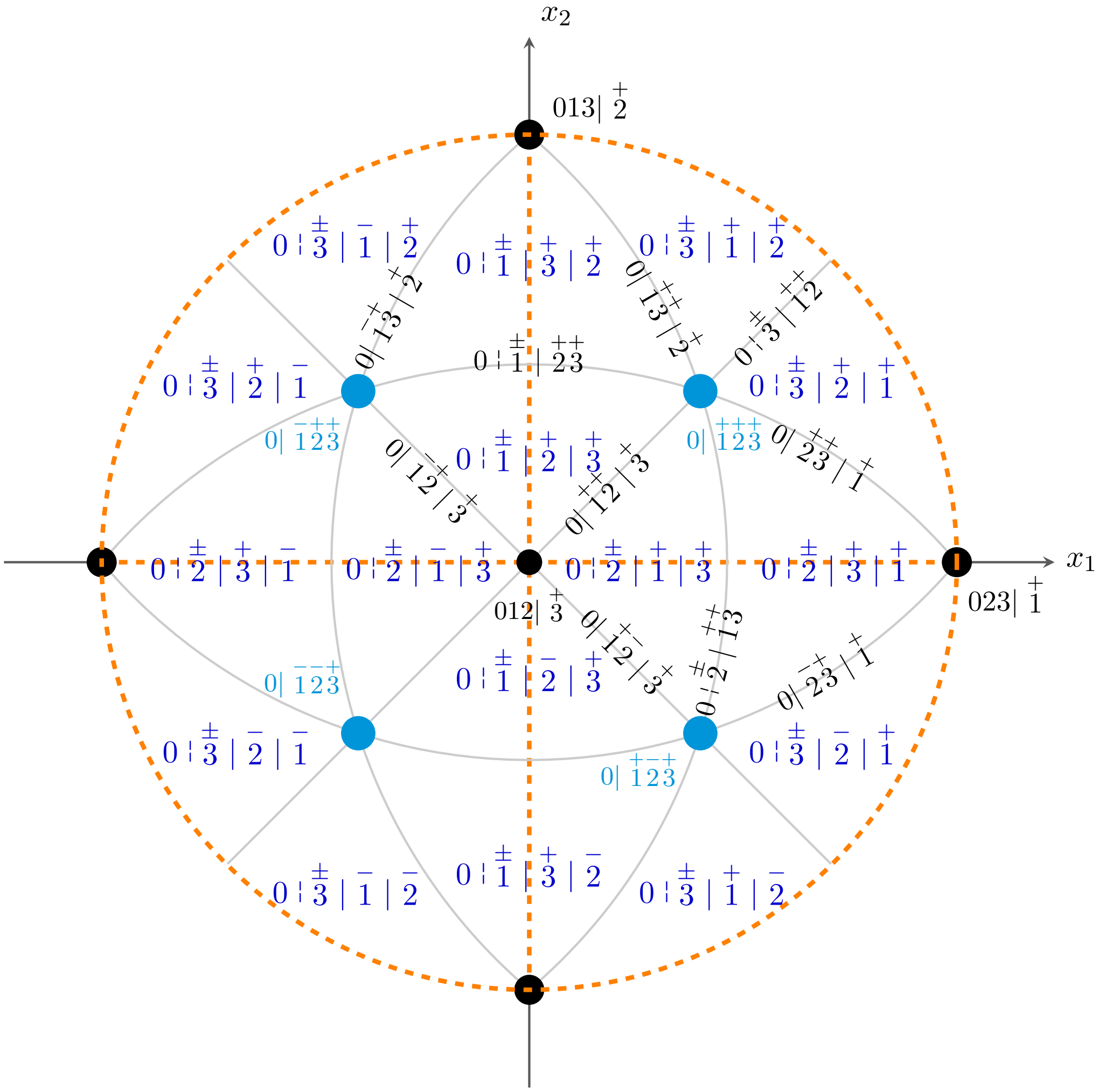
\begin{figure}[h]
    \centering
    \begin{tikzpicture}[scale=1.5, >=stealth]
     \draw[dashed, ultra thick, orange] (-3.5, 0) -- (3.5, 0);
    \draw[dashed, ultra thick, orange] (0, -3.5) -- (0, 3.5) ;
    
      \DOSP

      \draw[dashed, ultra thick, orange] (0,0) circle (3.5);
   \end{tikzpicture} 
    \caption{Dotted lines showing subdivision of the coxter complexes of type-$D_3$ into type-$A$ cones.}
    \label{fig:subdivD3}
\end{figure}
    
   We now consider a specialization of functions in $\NCQym_n^D$, by setting the variables $x_{-k}, \ldots, x_0, \ldots, x_k$ to $1$ and all other variables to $0$. We shall denote this specialization of a function $f \in \RR[[x_k : k \in \ZZ]]$ by $f(\textbf{1}^{[-k,k]})$. 
   
   If we view allowing variables to commute as forgetting information about the order of coordinates for the lattice points in the type-$D_n$ hyperplane arrangement, then we can view this specialization as further forgetting the value of the coordinates and only recording the total number of lattice points.

   For each term $x_p$ for some $p\in \ZZ^n$, its specialization equals $1$ if and only if $p \in [-k,k]^n$. Hence, for any type-$D_n$ OSP $\Phi$, 
   \[\MM_\Phi(\textbf{1}^{[-k,k]}) = |C(\Phi) \cap \ZZ_{[-k,k]}^n|,\]
   which is the Ehrhart polynomial of $C(\Phi) \cap \RR_{[-1,1]}^n$ given explicitly as follows.
   
   \begin{lemma}\label{lem: monomial poly}
   \[\MM_\Phi(\textbf{1}^{[-k,k]}) = 
\begin{cases}
    2{k \choose \ell} + {k \choose \ell-1},  & \text{if } |\Phi_0|=0 \text{ and } |\Phi_1|=1\\
    {k \choose \ell} & \text{ otherwise,}
\end{cases}
\]
where $\ell$ is the length of $\Phi$.
   \end{lemma}
   
   \begin{proof}
        The second case can be reduced to the type-$A$ case in \cite[Pg.\ 64]{BK15} by viewing $\Phi$ as an ordinary non-signed ordered set partition of $[n]-\Phi_0$. Then, it suffices to count the number of ways to choose $\ell$ distinct values from $\ZZ_{[1,k]}$ to be the absolute values for variables in $\Phi_1, \ldots,\Phi_\ell$ in increasing order.
        
        If $|\Phi_0|=0$ and $|\Phi_1|=1$, let $\Phi_1 = \{\stackrel{\pm}{a}\}$. Then, $x_a$ can be either positive, negative or zero, as long as it has the smallest absolute value among all variables. This can be reduced to the sum of three type-$A$ cones, illustrated by the subdivision by orange lines in Figure \ref{fig:subdivD3}. 
        \begin{itemize}
            \item If $x_a\neq0$, then the positive and negative cases each correspond to an ordinary non-signed ordered set partition of $[n]$ with length $\ell$ as above, producing $k \choose \ell$ points.
            \item If $x_a=0$, then it suffices to consider an ordinary non-signed ordered set partition $(\Phi_2|\cdots|\Phi_\ell)$ with length $\ell-1$, producing $k \choose \ell-1$ points.
        \end{itemize}
   \end{proof}

\subsection{The graded ring $NCQSym^D$}
Denote  $NCQSym^D := \bigoplus_{n\geq 0}NCQSym^D_n$. Although subsequent sections do not depend on the fact that $NCQSym^D$ is a graded ring, we describe a product on the monomial basis and show that $NCQSym^D$ is indeed closed under multiplication in type-$D$, analogous to the results in \cite{BERGERON_2009} for type-$A$ and in \cite{chow2001noncommutative} for type-$B$.

\begin{theorem}\label{thm:ring}
    $NCQSym^D$ is a graded ring with multiplication inherited from non-commutative formal power series.
\end{theorem}

In order to prove this theorem, we need the following definition. 

\begin{definition}
    For two ordered set partitions $\Phi = \Phi_1 | \cdots |\Phi_\ell$ and $\Psi= \Psi_1 | \cdots | \Psi_k$ of sets $A$ and $B$ respectively, a \textit{quasi-shuffle} of $\Phi$ and $\Psi$ is an ordered set partition $\Gamma = \Gamma_1 | \cdots | \Gamma_m$ of the disjoint union $A \sqcup B$ such that $\Phi = \Gamma_1 \cap A| \cdots | \Gamma_m\cap A$ and $\Psi = \Gamma_1 \cap B| \cdots | \Gamma_m\cap B$.
\end{definition}

\begin{example}
    Quasi-shuffles of $2|13$ and $4|5$ are
    \[2|13|4|5, 2|4|5|13, 4|5|2|13, 2|4|13|5, 4|2|13|5, 4|2|5|13,\]
    \[2|134|5, 24|5|13, 2|4|135, 4|25|13, 24|13|5, 4|2|135,\]
    \[24|135.\]
\end{example}

\begin{proof}[Proof of Theorem~\ref{thm:ring} ]
Let $\MM_\Phi \in NCQSym^D_n$ and $\MM_\Psi\in NCQSym^D_k$, where $\Phi$ and $\Psi$ are type-$D$ OSP of $[n]$ and $[k]$ respectively. Then, 
\[\MM_\Phi\MM_\Psi = \sum_\Gamma \MM_\Gamma,\]
where the summation is over type-$D$ OSP $\Gamma$ of $[n+k]$ of the forms described below. For ease of notation, we view $\Psi$ as type-$D$ OSP of $\{n+1, \ldots, n+k\}$ by shifting all numbers in $\Psi$ by $n$ from now onwards. The forms of $\Gamma$ depends on whether $\Phi$ and $\Psi$ contains $\pm$ sign or $0$. We proceed with a case-by-case analysis. Since exchange the order of $\Phi$ and $\Psi$ only results in a relabeling of numbers in $\Gamma$, it suffices to check the following four cases:
\begin{description}
    \item[Case 1: If neither $\Phi$ nor $\Psi$ contains $\pm$ sign] then the sum is over all $\Gamma$ of the form 
    \[\Phi_0 \cup \Psi_0 |(\text{ a quasi-shuffle of }\Phi_1|\Phi_2|\cdots \text{ and } \Psi_1|\Psi_2|\cdots).\]
    In other words, the non-zero part is defined in the same way as \cite[Eq.\ (15)]{BERGERON_2009}.
    Since $|\Phi_0|\neq 1$ and $|\Psi_0| \neq 1$, $|\Phi_0 \cup \Psi_0| \neq 1$. If $|\Phi_0| = |\Psi_0|=0$, then $|\Phi_1|\neq 1$ and $|\Psi_1| \neq 1$ implies $|\Gamma_1|\neq 1$ from shuffling. Hence, all $\Gamma$ of the above form are indeed valid modified ordered set partition of type-$D$.
    
    \item[Case 2: If $\Phi$ contains $\pm$ sign but $\Psi$ does not and $|\Psi_0| \neq 0$] then let $\Phi = 0 \ \brokenvert\stackrel{\pm}{a}|\Phi_2|\cdots$. The sum is over all $\Gamma$ of the form 
    \begin{align*}
    &\Psi_0 |(\text{ a quasi-shuffle of }\stackrel{+}{a}|\Phi_2|\cdots \text{ and } \Psi_1|\Psi_2|\cdots),\\
    \text{or } \quad &\Psi_0 |(\text{ a quasi-shuffle of }\stackrel{-}{a}|\Phi_2|\cdots \text{ and } \Psi_1|\Psi_2|\cdots),\\
    \text{or }\quad &\stackrel{ }{a}\cup \Psi_0 |(\text{ a quasi-shuffle of }\Phi_2|\cdots \text{ and } \Psi_1|\Psi_2|\cdots).
    \end{align*}
    Since $|\Psi_0| \geq 2$, all $\Gamma$ of the above forms are indeed valid ordered set partition of type-$D$.

    \item[Case 3: If $\Phi$ contains $\pm$ sign but $\Psi$ does not and $|\Psi_0| = 0$] then let $\Phi = 0 \ \brokenvert\stackrel{\pm}{a}|\Phi_2|\cdots$. The sum is over all $\Gamma$ of the form 
    \begin{align*}
      &0| (\text{ a quasi-shuffle of }\stackrel{+}{a}|\Phi_2|\cdots \text{ and } \Psi_1|\Psi_2|\cdots) \quad \text{ such that } \Gamma_1 \neq \{\stackrel{+}{a}\},\\
      \text{or  }\quad & 0| (\text{ a quasi-shuffle of }\stackrel{-}{a}|\Phi_2|\cdots \text{ and } \Psi_1|\Psi_2|\cdots) \quad \text{ such that } \Gamma_1 \neq \{\stackrel{-}{a}\},\\
      \text{or  }\quad & 0 \ \brokenvert \stackrel{\pm}{a} | (\text{ a quasi-shuffle of }\Phi_2|\cdots \text{ and } \Psi_1|\Psi_2|\cdots).
      \end{align*}
      All $\Gamma$ of the above forms are indeed valid ordered set partition of type-$D$.

       \item[Case 4: If both contain $\pm$ sign] then let $\Phi = 0 \ \brokenvert\stackrel{\pm}{a}|\Phi_2|\cdots$ and $\Psi = 0 \ \brokenvert\stackrel{\pm}{b}|\Psi_2|\cdots$. The sum is over all $\Gamma$ of the form 
       \[0 \ \brokenvert \stackrel{\pm}{a} | (\text{ a quasi-shuffle of }\Phi_2|\cdots \text{ and } \stackrel{+}{b}|\Psi_2|\cdots),\]
       \[\text{or  }\quad 0 \ \brokenvert \stackrel{\pm}{a} | (\text{ a quasi-shuffle of }\Phi_2|\cdots \text{ and } \stackrel{-}{b}|\Psi_2|\cdots), \]
        \[\text{or  }\quad 0 \ \brokenvert \stackrel{\pm}{b} | (\text{ a quasi-shuffle of }\stackrel{+}{a}|\Phi_2|\cdots \text{ and } \Psi_2|\cdots), \]
        \[\text{or  }\quad 0 \ \brokenvert \stackrel{\pm}{b} | (\text{ a quasi-shuffle of }\stackrel{-}{a}|\Phi_2|\cdots \text{ and } \Psi_2|\cdots), \]
        \[\text{or  }\quad 0ab| (\text{ a quasi-shuffle of }\Phi_2|\cdots \text{ and } \Psi_2|\cdots), \]
        \[\text{or  }\quad 0|ab| (\text{ a quasi-shuffle of }\Phi_2|\cdots \text{ and } \Psi_2|\cdots) \quad \text{ with }+\text{ or }-\text{ on } a\text{ and }b. \]
      All $\Gamma$ of the above forms are indeed valid ordered set partition of type-$D$.
\end{description}
\end{proof}

  \subsection{The fundamental basis}
 In this section, we discuss another natural basis for $\NCQym^D_n$, which combinatorially corresponds to intervals in the poset of type-$D_n$ OSPs and geometrically corresponds to half-open cones in the type-$D_n$ hyperplane arrangement.
  \begin{definition}
      For two type-$D_n$ OSPs $\Phi_c \leq \Phi_f$, define the \emph{fundamental non-commutative quasisymmetric function} of $\Phi_c$ and $\Phi_f$ to be
      \[\MF_{(\Phi_c;\Phi_f)} = \sum_{\Phi_c \leq \Phi \leq \Phi_f} \MM_\Phi.\]
  \end{definition}
  In order to define the fundamental basis, we need to consider a canonical refinement for each type-$D_n$ OSP $\Phi$. Let $\widehat{\Phi}$ be the finest refinement of $\Phi$ such that elements in each part $\Phi_i$ are listed in increasing order and the signs of elements in $\Phi_0$ are given positive signs, except for the smallest number which has sign $\pm$. Let $\MF_{(\Phi;\widehat{\Phi})}$ be denoted by $\MF_\Phi$.
  \begin{proposition} The set
      $\{\MF_\Phi \mid \Phi \text{ is a type-}D \text{ OSP of }[n]\}$ forms a basis of $\NCQym^D_n$, which we shall call the \emph{fundamental basis}. Further,
      \begin{equation}\label{eq: MinF}
      \MM_\Phi = \sum_{\Phi \leq \Psi \leq \widehat{\Phi}} (-1)^{\ell(\Psi) -\ell(\Phi)}\MF_\Psi.
      \end{equation}
  \end{proposition}
  \begin{proof}
    Since both the monomial basis and the conjectured fundamental basis are indexed by type-$D_n$ OSPs, the claim that the set of $\MF_\Phi$  forms a basis follows from Equation \eqref{eq: MinF}.
      To prove Equation \eqref{eq: MinF}, we show the coefficient of $\MM_\Psi$ on the right hand side is $0$, for each type-$D_n$ OSP $\Psi$ with $\Phi < \Psi \leq \hat{\Phi}$. The only summands contributing to the coefficient of  $\MM_\Psi$ are those of the form $\MF_{\Psi_c}$ for some $\Phi \leq \Psi_c \leq \Psi$.

      The proof is a straightforward argument similar to that of \cite[Lem.\ 2.2.5]{chow2001noncommutative} for the commutative type-$B$ case. Let us refer to the lines in the notation of OSP separating the blocks as \textit{dividers}. Each $\Psi$ has $(\ell(\Psi) -\ell(\Phi))$ extra dividers compared with $\Phi$. Each $\Psi_c$ of length $\ell(\Psi)-i$ is obtained by removing $i$ number of these extra dividers. Hence for each $0 \leq i \leq \ell(\Psi) -\ell(\Phi)$, the sum in Equation \eqref{eq: MinF} includes $\binom{\ell(\Psi) -\ell(\Phi)}{i}$ number of $\Psi_c$'s with length  $\ell(\Psi)-i$. So the coefficient  of $\MM_\Psi$ on the right hand side is given by
      \[\sum_{i=0}^{\ell(\Psi) -\ell(\Phi)}(-1)^{\ell(\Psi)-\ell(\Phi)-i}\binom{\ell(\Psi) -\ell(\Phi)}{i}=0.\]
  \end{proof}

\begin{remark}
     If the variables are allowed to commute in $\MF_\Phi$, we recover the fundamental basis for quasisymmetric function of type-$D$. If we additionally restrict to $\MF_\Phi$ with $\hat{\Phi}$ containing only the positive sign or $\pm$, this coincides with the fundamental basis in \cite[Sec.\ 4.3]{Huang16}. 
    \end{remark}
Geometrically, an interval $[\Phi_c,\Phi_f]$ in the poset of type-$D_n$ OSPs corresponds to union of cones in the hyperplane arrangement:\[\bigcup_{\Phi_c \leq \Phi \leq \Phi_f} C(\Phi),\]
which we shall denote by $I_{[\Phi_c, \Phi_f]}$.
Its intersection with the closed cube
\[I_{[\Phi_c, \Phi_f]}\cap \RR_{[-k,k]}^n\]
is a half-open simplex of dimension $d=\ell(\Phi_f)$ with $r=\ell(\Phi_c)$ number of open facets.

  Consider the specialization $x\rightarrow\textbf{1}^{[-k,k]}$ as before. Since $\MM_\Phi(\textbf{1}^{[-k,k]})$ gives the number of lattice points in the open cone $C(\Phi)$ with coordinates in $[-k,k]$, it follows that
     \[\MF_{[\Phi_c, \Phi_f]}(\textbf{1}^{[-k,k]}) = |I_{[\Phi_c, \Phi_f]} \cap \ZZ_{[-k,k]}^n|.\]
      which is the Ehrhart polynomial of $I_{[\Phi_c, \Phi_f]} \cap \RR_{[-1,1]}^n$.

      If $\Phi_f$ does not contain the $\pm$ sign, then $I_{[\Phi_c, \Phi_f]}\cap \RR_{[-k,k]}^n$ is lattice equivalent to the half-open standard simplex
      \[\Delta^d_r=\{x\in \RR^{d+1} \mid x_1+x_2+\cdots+x_{d+1}=1 \text{ and } x_1,\ldots x_{r}>0 \text{ and } x_{r+1},\ldots, x_{d+1} \geq 0\},\]
      with Ehrhart polynomial $\binom{k+d-r}{d}$, as in the type-$A$ case in \cite{BK15}.
      Otherwise, when $\Phi_f$ contains the $\pm$ sign, the lattice point count is given as follows.

\begin{proposition}
     \begin{equation} \label{eq: fundamental count}
        \MF_\Phi(\textbf{1}^{[-k,k]}) = \begin{cases}
    {k-r-1+n \choose n} + {k-r+n \choose n},  & \text{if } |\Phi_0|\geq 2\\
    2{k-r+n \choose n},  & \text{if } |\Phi_0|=0 \text{ and } |\Phi_1|\geq 2\\
    {k-r+n \choose n} + {k-r+n+1 \choose n},  & \text{if } |\Phi_0|=0 \text{ and } |\Phi_1|=1.
\end{cases}
\end{equation}
where $r$ is the length of $\Phi$. More generally, 
$\MF_{[\Phi, \Phi_f]}(\textbf{1}^{[-k,k]})$ is given by replacing $n$ by $\ell(\Phi_f)$ in Equation \eqref{eq: fundamental count} for any $\Phi_f \geq \Phi$.
\end{proposition}

\begin{proof}
Each $n$-dimensional cone $C(\widehat{\Phi})$ of some type-$D_n$ ordered set partition
    $\widehat{\Phi} =  0 \ \brokenvert\stackrel{\pm}{\sigma_1}|\sigma_2|\cdots|\sigma_n$,
    with a permutation $\sigma\in S_n$, is surrounded by $n$ faces corresponding to the $n$ type-$D_n$ ordered set partitions that $\widehat{\Phi}$ covers.
    \begin{align*}
         &0 |\stackrel{-}{\sigma_1}\sigma_2|\sigma_3|\cdots|\sigma_n\\
          &0 |\stackrel{+}{\sigma_1}\sigma_2|\sigma_3|\cdots|\sigma_n\\
        &0 \ \brokenvert\stackrel{\pm}{\sigma_1}|\sigma_2\sigma_3|\cdots|\sigma_n\\
        & \cdots\\
        &0 \ \brokenvert\stackrel{\pm}{\sigma_1}|\sigma_2|\sigma_3|\cdots|\sigma_{n-1}\sigma_n,
    \end{align*}
    
    To count the number of lattice points in $I_{[\Phi, \widehat{\Phi}]}\cap \RR_{[-k,k]}^n$, we subdivide it into two subregions based on the sign of the $\sigma_1$-coordinate, such that each subregion is lattice equivalent to some half-open standard simplex. The first two cones corresponding to 
    $\Psi_-= 0 |\stackrel{-}{\sigma_1}\sigma_2|\sigma_3|\cdots|\sigma_n \text{ and } \Psi_+=0 |\stackrel{+}{\sigma_1}\sigma_2|\sigma_3|\cdots|\sigma_n$ are each contained in one subregion, while the remaining cones are each subdivided across both subregions. We now consider three cases based on which of these cones correspond to open faces of $I_{[\Phi, \widehat{\Phi}]}\cap \RR_{[-k,k]}^n$, as illustrated in the example in Figure \ref{fig:subregions}.

\begin{figure}[h]
    \centering
    \begin{tikzpicture}[scale=1.1]

  \begin{scope}[shift={(0,0)}]
    \node[anchor=west] at (-2.1, 2.25) {\large ${\Phi} = 012$};
    \node[anchor=west] at (-2.1, 1.70) {with $r = 0$};

    \draw[thick]         (-1.9, 0.8) -- (-0.08, 0.8);
    \draw[dashed, thick] (-0.08, 0.8) -- (-0.08, -1.1);
    \draw[thick]         (-1.9, 0.8) -- (-0.08, -1.1);

    \draw[thick]         (0.08, 0.8) -- (1.9, 0.8);
    \draw[ thick]    (0.08, 0.8) -- (0.08, -1.1);
    \draw[ thick]   (1.9, 0.8) -- (0.08, -1.1);

    \node[anchor=north] at (0, -1.45) {\large $\Delta_{r+1}^n \text{ and } \Delta_r^n$};
  \end{scope}

  \begin{scope}[shift={(5.4,0)}]
    \node[anchor=west] at (-2.1, 2.25) {\large ${\Phi} = 0 \,\big|\, \overset{-}{1}\overset{+}{2}$};
    \node[anchor=west] at (-2.1, 1.70) {with $r = 1$};

    \draw[thick]         (-1.9, 0.8) -- (-0.08, 0.8);
    \draw[dashed, thick] (-0.08, 0.8) -- (-0.08, -1.1);
    \draw[thick]         (-1.9, 0.8) -- (-0.08, -1.1);

    \draw[thick]         (0.08, 0.8) -- (1.9, 0.8);
    \draw[ thick]    (0.08, 0.8) -- (0.08, -1.1);
    \draw[dashed, thick] (1.9, 0.8) -- (0.08, -1.1);

    \node[anchor=north] at (0, -1.45) {\large $\Delta_r^n \text{ and } \Delta_r^n$};
  \end{scope}

  \begin{scope}[shift={(10.8,0)}]
    \node[anchor=west] at (-2.1, 2.25) {\large ${\Phi} = 0 \ \brokenvert\stackrel{\pm}{1}|\stackrel{+}{2}$};
    \node[anchor=west] at (-2.1, 1.70) {with $r = 2$};

    \draw[thick]         (-1.9, 0.8) -- (-0.08, 0.8);
    \draw[dashed, thick] (-0.08, 0.8) -- (-0.08, -1.1);
    \draw[dashed, thick] (-1.9, 0.8) -- (-0.08, -1.1);

    \draw[thick]         (0.08, 0.8) -- (1.9, 0.8);
    \draw[ thick]    (0.08, 0.8) -- (0.08, -1.1);
    \draw[dashed, thick] (1.9, 0.8) -- (0.08, -1.1);

    \node[anchor=north] at (0, -1.45) {\large $\Delta_r^n \text{ and } \Delta_{r-1}^n$};
  \end{scope}

\end{tikzpicture}
    \caption{An example of $n=2$ for the three cases.}
    \label{fig:subregions}
\end{figure}
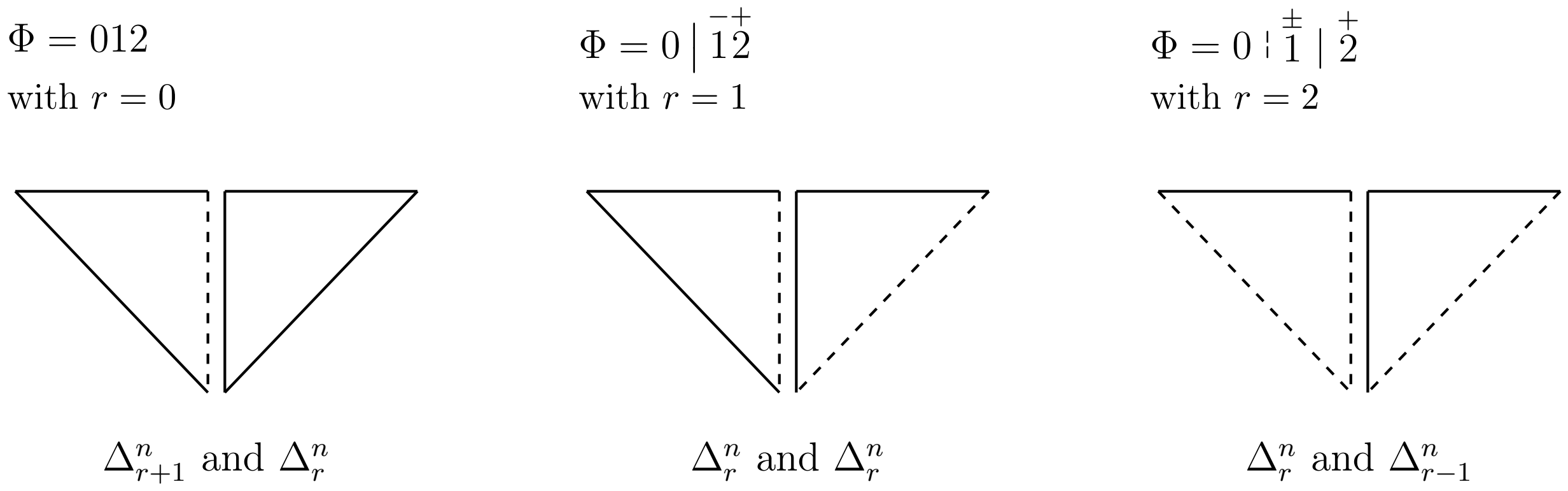

    \begin{enumerate}
        \item If $|\Phi_0|\geq 2$, then both $\Psi_-$ and $\Psi_-$ are closed faces of $I_{[\Phi, \widehat{\Phi}]}\cap \RR_{[-k,k]}^n$. Hence, each of the $r$ open faces spans across both subregions. It follows that the two subregions are lattice equivalent to $\Delta^n_{r+1}$ and $\Delta^n_{r}$, where the additional open face to one of the subregions is because the boundary between the two subregions should not be counted twice.
        \item If $|\Phi_0|=0 \text{ and } |\Phi_1|\geq 2$, then exactly one of $\Psi_+$ and $\Psi_-$ is an open face of $I_{[\Phi, \widehat{\Phi}]}\cap \RR_{[-k,k]}^n$. Assign the subregion with this open face to contain the boundary between the two subregions, then both subregions are now lattice equivalent to $\Delta^n_{r}$.
        \item If $|\Phi_0|=0 \text{ and } |\Phi_1|=1$, then both $\Psi_-$ and $\Psi_-$ are open faces and only the remaining $r-2$ open faces spans across both subregions. Hence, each subregion contains $r-1$ open facets of $I_{[\Phi, \widehat{\Phi}]}\cap \RR_{[-k,k]}^n$. It follows that the two subregions are lattice equivalent to $\Delta^n_{r}$ and $\Delta^n_{r-1}$, where the additional open face to the first subregion is again because the boundary between the two subregions should not be counted twice.
    \end{enumerate}

    The proposition then follows by applying the Ehrhart polynomial of the half-open standard simplex $\Delta^n_r$.
    
\end{proof}

\section{Scheduling non-commutative quasisymmetric function of type-$D$} \label{sec: scheduling function}
In \cite{Gebhard2001}, Gebhard and Sagan introduced chromatic symmetric functions in non-commuting variables for vertex-colorings of graphs. We now utilize non-commutative quasisymmetric functions as a tool to study scheduling problems of type-$D$ and prove Theorem \ref{thm: countingpoly}.  Let $S$ be a scheduling problem of type-$D$ on $n$ variables. 
\begin{definition}
     The \textit{type-$D$ scheduling non-commutative quasisymmetric function of $S$} is
    \[\MS_S = \sum_{p \text{ solves } S} x_p,\]
    where the summation is over all $p \in \ZZ^n$ that is a solution for $S$.
\end{definition}

\begin{lemma}
    The scheduling non-commutative quasisymmetric function of $S$ is a non-commutative quasisymmetric functions of type-$D_n$.
\end{lemma}

\begin{proof}
For each type-$D_n$ OSP $\Phi$, either all lattice points in $C(\Phi)$ solves $S$ or none does, since the atomic formula $\pm x_i \leq \pm x_j$ only determines which side of the type-$D_n$ hyperplane solutions belong to. Say \textit{$\Phi$ solves $S$ }if a (equivalently, all) lattice points of $C(\Phi)$ solves $S$. Then,
\[\MS_S = \sum_{\Phi \text{ solves } S} \MM_\Phi.\]
\end{proof}

\begin{example}
    For the directed arboricity problem $A$ of the following graph,

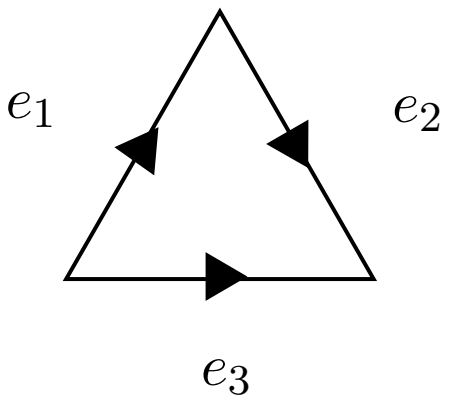
\tikzset{every picture/.style={line width=0.75pt}} 
\begin{center}

\tikzset{every picture/.style={line width=0.75pt}} 

\begin{tikzpicture}[x=0.75pt,y=0.75pt,yscale=-1,xscale=1]

\draw   (138.59,76.87) -- (177.17,144) -- (100,144) -- cycle ;
\draw  [fill={rgb, 255:red, 0; green, 0; blue, 0 }  ,fill opacity=1 ] (122.6,106.7) -- (121.68,117.08) -- (113.11,111.01) -- cycle ;
\draw  [fill={rgb, 255:red, 0; green, 0; blue, 0 }  ,fill opacity=1 ] (160.25,115.27) -- (151.2,110.1) -- (160.3,104.85) -- cycle ;
\draw  [fill={rgb, 255:red, 0; green, 0; blue, 0 }  ,fill opacity=1 ] (144.5,143.37) -- (135.5,148.62) -- (135.5,138.12) -- cycle ;

\draw (91.37,101.49) node   [align=left] {$e_1$};
\draw (188.37,102.49) node   [align=left] {$e_2$};
\draw (140.37,168.49) node   [align=left] {$e_3$};

\end{tikzpicture}

\end{center}
its scheduling non-commutative quasisymmetric function is
\[\MS_A = \sum_{(i,j,k)\in \ZZ^3} x_ix_jx_k - \sum_{i\in \ZZ} x_ix_ix_{-i}.\]
\end{example}

\begin{remark}
For the graph vertex-coloring problem, chromatic symmetric functions defined by Stanley in \cite{STANLEY1995166} are recovered by allowing the variables to commute in chromatic non-commutative symmetric functions from \cite{Gebhard2001} .

Now for any type-$D$ scheduling problem $S$, if variables in the scheduling non-commutative quasisymmetric function are allowed to commute, we have the quasisymmetric function
    \[\sum_{\Phi \text{ solves } S} M_\Phi.\]

    Even when $S$ is a directed arboricity problem, this function is not necessarily symmetric. Directed arboricity only views all positive integers symmetrically. In other words, its scheduling non-commutative quasisymmetric function remains the same if one simultaneously apply the same permutation to $x_i$'s and $x_{-i}$'s for $i>0$. Furthermore, if $a$ is a solution to directed arboricity, so is $-a$. This is because the problem does not care which magnitude or sign $x_i$ is assigned as long as the colors are different among edges in a cycle with respect to directions. However, $x_0$ is not necessarily symmetric with other variables. In the example above, $x_0x_0x_0$ is not a term in $\MS_A$ but all other $x_ix_ix_i$ are.
\end{remark}

The enumeration of solutions can now be computed as a specialization of the scheduling non-commutative quasisymmetric function. 
\begin{lemma}
    For the \textit{scheduling counting function} of $S$,
    \[\chi_S(k)= \MS_S(\textbf{1}^{[-k,k]})=\sum_{\Phi \text{ solves } S} \MM_\Phi(\textbf{1}^{[-k,k]}).\]
\end{lemma}
\begin{proof}
This follows from the fact that for each term $x_p$ in $\MS_S$, $p$ is a solution of $S$, and additionally, $x_p$ evaluates to $1$ if and only if $p \in [-k,k]^n$.
\end{proof}
\begin{remark}
    We include Macaulay 2 code for computing directed arboricity polynomial $\MA_M(k)$ as an ancillary file on arXiv. The code first considers the cones forbidden by each circuit $C$ and take their union:
    \[\bigcup_{\text{circuit } C \text{ of } G} \{\text{cones forbidden by circuit } C\}.\]

    Then, the code sums over the polynomial representing the number of lattice points in each forbidden cone, and subtracts from the total number of choices for the ground set $E$.

    \begin{equation} \label{totalMinusForbidden}
        \MA_G(k) = (2k+1)^{|E|}-\sum_{\text{forbidden cone } \Phi}\MM_\Phi(\textbf{1}^{[-k,k]})
    \end{equation}
\end{remark}
\begin{proof}[Proof of Theorem \ref{prop: basicProp}(d)]
The maximal dimensional cones are never forbidden since all edges assigned with distinct absolute value is a proper coloring. Hence for any forbidden cone $\Phi$, degree of $\MM_\Phi(\textbf{1}^{[-k,k]})$ is less than $|E|$. The result follows from Expression \eqref{totalMinusForbidden}.

\end{proof}
\begin{remark} \label{rem: type A and D}
    Although scheduling counting functions of type $A$ and $D$ are distinct in general, in the special case when a scheduling problem $S$ only involves unsigned atomic formulas $x_i \leq x_j$, then $S$ can be viewed as a boolean formula of type-$A$. In this case,
\[\chi_{S}(k) = \chi_{S}^{\text{type-}A}(2k+1),\]
where $\chi_{S}^{\text{type-}A}(t)$ is the scheduling counting functions of type-$A$ introduced in ~\cite{BK15}, given by the number of solutions to $S$ in $\ZZ_{[1,t]}^n$. This equality is obtain by translating the type-$D$ total solution space $\ZZ_{[-k,k]}^n$ to the $n$-cube $\ZZ_{[1,2k+1]}^n$. Since no signs are involved in the inequalities in $S$, any solutions are preserved under the translation.
\end{remark}
We are now ready to prove the main theorem.

\begin{proof}[Proof of Theorem \ref{thm: countingpoly}]
    The specialization \[\MM_\Phi(\textbf{1}^{[-k,k]}) ={k \choose \ell(\Phi)} \text{ or }  2{k \choose \ell(\Phi)} + {k \choose \ell(\Phi)-1}\] from Lemma \ref{lem: monomial poly} is a polynomial in $k$, and thus so is their sum $\chi_S(k)$ for any scheduling problem $S$ of type-$D_n$. 

    In the special case when $S$ is a directed arboricity problem, directed arboricity views all positive integers symmetrically. If $\Phi$ solves $S$, so do all $\ell(\Phi)!$ permutations of $\Phi$, canceling out any denominator of $\MM_\Phi(\textbf{1}^{[-k,k]})$. Hence, the directed arboricity polynomial has integer coefficients.
\end{proof}

\section{Partitionability} \label{sec: partitionability}
For a type-$D$ scheduling problem $S$, we additionally consider the geometric question of partitionability for the solution set of $S$. The results for type-$A$ in \cite[Sec.\ 4]{BK15} still apply, with minor modifications in the setting which we introduce below. 

\begin{definition}
    A subset $A$ of the cube $\RR_{[-k,k]}^n$ is said to be \textit{type-$D$ partitionable} if it can be expressed as a disjoint union of half-open $n$-dimensional simplices of the form $I_{[\Phi_c, \Phi_f]} \cap \RR_{[-k,k]}^n$ corresponding to intervals $[\Phi_c, \Phi_f]$ in the poset of type-$D$ OSPs.
\end{definition}

We extend the setting in \cite[Sec.\ 4]{BK15} to type-$D$ and provide a sufficient condition for when the solution set of $S$ is indeed partitionable.
\begin{definition}
    An \textit{almost open conjunction} of type-$D_n$ is a boolean formula equivalent to a conjunction of formulas of the form $ \pm x_i \leq \pm x_j$ or $ \pm x_i < \pm x_j$ for $i,j \in [n]$, such that at most one of the atomic formulas involves a weak inequality. The \textit{dimension} of an almost open conjunction is the dimension of its solution set in $\RR^n$.
\end{definition}

\begin{theorem} \label{thm: partitionability}
    For any type-$D$ scheduling problem $S$ that is equivalent to a disjoint disjunction of almost open full-dimensional conjunctions, its set of solutions the cube $\RR_{[-k,k]}^n$ is type-$D$ partitionable.
\end{theorem}

\begin{proof}
    Since type-$D$ triangulation of the open cube is still regular, the proof of \cite[Thm.\ 4.2]{BK15} also works in the type-$D$ setting.
\end{proof}

Since the algebraic counterparts to intervals in the poset of type-$D_n$ OSPs are functions of the form $\MF_{[\Phi_c,\Phi_f]}$, we obtain the following corollary.

\begin{corollary}
    Let $S$ be as given as in Theorem \ref{thm: partitionability}. Then, the scheduling non-commutative quasisymmetric function $\MS_S$ can be written as a sum of functions of the form $\MF_{[\Phi_c,\Phi_f]}$.
\end{corollary}

\section{Further examples} \label{sec: examples}
For certain classes of oriented matroids, we provide closed form formulas for their directed arboricity polynomials.

\subsection{Cycle graph $C_n$ and uniform matroids $U^{n-1}_n$} \label{sec: uniform rank n-1}
The graphical matroid of the cycle graph $C_n$ is $U^{n-1}_n$, which has exactly one reorientation class. Hence, the directed arboricity polynomial associated with any oriented matroid with underlying matroid $U^{n-1}_n$ is the same, which we denote as $\MA_{C_n}(k)$.

\begin{proposition}
    For any oriented matroid of $U^{n-1}_n$, the directed arboricity polynomial is 
\[\MA_{C_n}(k) = (2k+1)^n - (2k+1).\]
\end{proposition}

\begin{proof}
Since there is only one circuit in $C_n$, if one edge is assigned one of the $2k+1$ possible values, then there is exactly one way to color the remaining edges to make a monochromatic signed circuit. We subtract such forbidden colorings from the total $k$-solution space $\ZZ_{[-k,k]}^n$ to obtain
\[\MA_{C_n}(k) = (2k+1)^n - (2k+1).\]
\end{proof}
We lists $\MA_{C_n}(k)$ explicitly for the first few values of $n$.

\vspace{5pt}
\begin{center}
\begin{tabular}{|c|l|} 
 \hline
 n & $\MA_{C_n}(k)$\\
\hline
2& $4x^2 + 2x$\\
3& $8x^3 + 12x^2 + 4x$\\
4& $16x^4 + 32x^3 + 24x^2 + 6x$\\
5& $32x^5 + 80x^4 + 80x^3 + 40x^2 + 8x$\\
\hline
\end{tabular}
\end{center}
\vspace{10pt}

By Remark \ref{rem: type A and D}, if each circuit of an oriented matroid $M$ has either all positive or all negative elements, then
\[\MA_{M}(k) = \MA_{M}^{\text{type-}A}(2k+1),\]
where $\MA_{M}^{\text{type-}A}(t)$ is the arboricity polynomial for the underlying matroid of $M$ of type-$A$ introduced in ~\cite{BK15}. The matroid $U^{n-1}_n$ can be oriented to satisfy this condition.

\begin{proposition}
    A matroid can be oriented such that each circuit has either all positive or all negative elements if and only if the matroid is a direct sum of $U^{n-1}_n$ and $U^m_m$ for various $n,m$.
\end{proposition}

\begin{proof}
     The direct sum of $U^{n-1}_n$ and $U^m_m$ for various $n,m$ is the graphical matroid of a graph with each connected component being a cycle graph $C_n$ or a tree with $m$ edges. One can always orient the edges such that they all flow in the same direction around each cycle.

    Conversely, let $\tilde{\MC}$ be the set of signed circuit of an oriented matroid such that for any $\tilde{X}\in \tilde{\MC}$, either $X^+ = \emptyset$ or $X^- = \emptyset$. 

    We show that all circuits in $\tilde{\MC}$ are disjoint subsets of the ground set. For the sake of contradiction, if $\tilde{X} \neq -\tilde{Y}$ and $e \in X^+\cap Y^-$, then $X^- = Y^+ = \emptyset$. Weak elimination axiom implies that there exists $\tilde{Z}\in \tilde{\MC}$ such that $Z^+ \subset X^+-e \subset X^+$ and $Z^- \subset Y^--e\subset Y^-$.
    Using the minimal support axiom, if $Z^+ \neq \emptyset$, then $\tilde{Z} = \tilde{X}$, contradicting $Z^+ \subset X^+-e$. Similarly, assuming $Z^- \neq \emptyset$ will also lead to a contradiction with the minimality of $Y$. Since circuits in $\tilde{\MC}$ should each only contain one sign, we can conclude that if $\tilde{X} \neq -\tilde{Y}$, then $X \cap Y = \emptyset$. Uniform matroid $U^{n-1}_n$ has exactly one circuit and $U^m_m$ has no circuit. A matroid with all circuits mutually disjoint can be written as the disjoint union of $U^{n-1}_n$'s and $U^m_m$'s.
\end{proof}

\begin{corollary}
    For any graph $G$ isomorphic to a direct sum of cycle graphs and trees, the directed arboricity polynomial for any orientation of $G$ is 
    \[\MA_{G}(k) = \MA_{G}^{\text{type-}A}(2k+1).\]
\end{corollary}
\subsection{Theta graph $\Theta_n$ and uniform matroids $U^{1}_n$} The theta graph $\Theta_n$ is the graph with two vertices and $n$ edges between them. Since any pair of edges forms a circuit, the graphical matroid of the theta graph $\Theta_n$ is $U^{1}_n$, which also has exactly one reorientation class. Hence, any orientations of $U^{1}_n$ has the same directed arboricity polynomial, which we denote by $\MA_{\Theta_n}(k)$.

\begin{proposition}
    For any oriented matroid of $U^1_n$, the directed arboricity polynomial is 
\[\MA_{\Theta_n}(k) = \sum_{m=1}^n2^m{k \choose m}S(n,m)m! + n\sum_{m=1}^{n-1}2^m{k \choose m}S(n-1,m)m!,\]
where $S(k,m)=\frac{1}{m!} \sum_{j=0}^{m} (-1)^{m-j} \binom{m}{j} j^k$ is the Stirling number of the second kind.
\end{proposition}
\begin{proof}
    We proceed with an elementary counting argument. Without the loss of generality, we consider an orientation of the theta graph $\Theta_n$ where all edges are directed towards the same vertex. Then, a monochromatic signed circuit occurs when two edges are both assigned the value $0$ or assigned with $c$ and $-c$ for some $c \in [k]$. For each $c \in [k]$, only $c$ or only $-c$ can be used by a proper coloring but not both. We divide all proper $k$-colorings into two cases, based on whether $0$ is used or not, which provides the two terms in the above formula respectively.

    We first consider $k$-colorings with no edge colored by $0$. Let $m$ be the number of distinct magnitudes of colors used, where $1 \leq m \leq n$. There are $\binom{k}{m}$ ways to choose $m$ magnitudes out of the $k$ possible ones. Also, either the positive or negative value can be picked for each of the $m$ magnitudes, contributing to a factor of $2^m$. The Stirling number of the second kind $S(n,m)$ counts the number of ways to partition the $n$ edges into $m$ blocks. Finally, there are $m!$ ways to assign the $m$ colorings to the blocks, resulting in the first term in the formula above.

    In the second case where $0$ is used by a $k$-coloring, exactly one of the $n$ edges can be assigned $0$. The number of ways to proper color the remaining $n-1$ edges with nonzero values is the same as the previous case, obtaining the second term in the formula above.
\end{proof}

We lists $\MA_{\Theta_n}(k)$ explicitly for the first few values of $n$.
\vspace{5pt}
\begin{center}
\begin{tabular}{|c|l|} 
 \hline
 n & $\MA_{\Theta_n}(k)$\\
\hline
2& $4x^2 + 2x= 2x(2x + 1)$\\
3& $8x^3= (2x)^3$\\
4& $16x^4 - 16x^3 + 12x^2 - 2x= 2x(8x^3 - 8x^2 + 6x - 1)$\\
5& $32x^5 - 80x^4 + 120x^3 - 80x^2 + 20x= 4x(8x^4 - 20x^3 + 30x^2 - 20x + 5)$\\
\hline
\end{tabular}
\end{center}
\vspace{10pt}

\subsection{Uniform matroids $U^2_n,\ n\geq 3$}


\begin{proposition} For any oriented matroid of $U^2_n$, the directed arboricity polynomial is 
    \[\MA_{U^2_n}(k) = \sum_{m=n-2}^n {n \choose m} \sum_{l=1}^m {k \choose l} \sum_{i_1 + \cdots + i_l = m} {m \choose i_1, \ldots , i_l}2^l \cdot i_1 \cdots i_l,\]
    where the last sum is over all compositions of $m$ with each $i >0$.
\end{proposition}

\begin{proof}
    The matroid $U^2_n$ has exactly one reorientation class up to permuting elements in the ground set. Permuting variables does not change the number of solutions. Hence, any orientation of $U^2_n$ induces the same directed arboricity polynomial. Without the loss of generality, we consider the orientation of $U^2_n$ realized by the matrix
    \[\begin{bmatrix}
        1 & 1 & 1 & 1 & \cdots & 1\\
        0 & 1 & 2 & 3 & \cdots & n-1
    \end{bmatrix}.\]

    Signed circuits of this oriented matroids are of the form $\{i,k\}\sqcup \{j\}$ with $j$ having opposite signs from $i,k$ for any $1 \leq i <j<k \leq n$. Monochromatic signed circuits only occur when $0$ is used more than twice or when there exists $c 
    \in [k]$ with elements $ e_1 < \cdots <e_d$ in the ground set assigned with magnitude $c$ such that the sign of the color changes at least twice from $e_1$ to $e_d$.

    For a proper $k$-coloring, let $m$ be the number of elements being assigned a nonzero value, with $n-2 \leq m \leq n$. We first note that there are $\binom{n}{m}$ ways to choose which of the $m$ elements to be given nonzero magnitudes. Let $l$ be the number of magnitudes used by a $k$-coloring, with $\binom{k}{l}$ possible choices from magnitudes in $[k]$. The $m$ ground set elements is then partitioned into $l$ blocks corresponding to the $l$ different magnitudes, of size $i_1, \ldots, i_l$ respectively. This contributes to the factor of ${m \choose i_1, \ldots , i_l}$. Since each magnitude is allowed to change sign once, there are $i_1 \cdots i_l$ choices for where to change sign for the $l$ blocks. We can further choose whether to begin with positive or negative value for each magnitude, contributing to a factor of $2^l$ and the proposition follows.
\end{proof}

We lists $\MA_{U_n^2}(k)$ explicitly for the first few values of $n$.
\vspace{5pt}
\begin{center}
\begin{tabular}{|c|l|} 
 \hline
 n & $\MA_{U_n^2}(k)$\\
\hline
3& $8x^3+12x^2+4x$\\
4& $16x^4+32x^3+8x^2$\\
5& $32x^5+80x^4-2x$\\
6& $64x^6+192x^5-80x^4+16x^2$\\
\hline
\end{tabular}
\end{center}
\vspace{10pt}

\section*{Acknowledgments}
We are grateful to Jonathan Leake, Andres Vindas Melendez, Sinai Robins, Mike Zabrocki and Thomas Zaslavsky for the helpful conversations during the writing of this paper. We particular thank Chris Eur for sharing with us his Macaulay 2 code for computing type-$A$ arboricity polynomials, of which the code for type-$D$ directed arboricity polynomials is built on top.

\section*{AI disclosure}
The authors provided hand-drawn versions of Figures \ref{fig: B_2}, \ref{fig: D_2}, \ref{fig:D3}, \ref{fig:subdivD3}, and \ref{fig:subregions} while their tikz codes were written with the assistance of Germini (3.6 Thinking).

\bibliographystyle{plain}

\bibliography{references}

@article{BK15,
title = {Scheduling problems},
journal = {Journal of Combinatorial Theory, Series A},
volume = {139},
pages = {59-79},
year = {2016},
issn = {0097-3165},
doi = {https://doi.org/10.1016/j.jcta.2015.11.001},
url = {https://www.sciencedirect.com/science/article/pii/S0097316515001387},
author = {Felix Breuer and Caroline J. Klivans},
}

@article{Huang16,
title = {A tableau approach to the representation theory of 0-Hecke algebras},
journal = {Annals of Combinatorics},
volume = {20},
pages = {831–868},
year = {2016},
doi = {https://doi.org/10.1007/s00026-016-0338-5},
author = {Huang, Jia}
}

@article{NashWilliams1961EdgeDisjoint,
  title={Edge-disjoint spanning trees of finite graphs},
  author={{C. St.J. A. Nash-Williams}},
  journal={Journal of the London Mathematical Society},
  volume={s1-36},
  number={1},
  pages={445--450},
  year={1961}
  }

@misc{breuer2025arboricitypolynomial,
 title={The arboricity polynomial}, 
 author={Felix Breuer and Caroline J Klivans},
 year={2025},
 howpublished = {Preprint, {arXiv}:2505.02822 [math.{CO}]},
 url={https://arxiv.org/abs/2505.02822}, 
 arXiv = {arXiv:2505.02822}
}

@article{ZASLAVSKY1982215,
title = {Signed graph coloring},
journal = {Discrete Mathematics},
volume = {39},
number = {2},
pages = {215-228},
year = {1982},
issn = {0012-365X},
doi = {https://doi.org/10.1016/0012-365X(82)90144-3},
url = {https://www.sciencedirect.com/science/article/pii/0012365X82901443},
author = {Thomas Zaslavsky}
}

@article{BERGERON_2009,
   title={The Hopf algebras of symmetric functions and quasisymmetric functions in non-commutative variables are free and cofree},
   volume={08},
   ISSN={1793-6829},
   url={http://dx.doi.org/10.1142/S0219498809003485},
   DOI={10.1142/s0219498809003485},
   number={04},
   journal={Journal of Algebra and Its Applications},
   publisher={World Scientific Pub Co Pte Ltd},
   author={Bergeron, Nantel and Zabrocki, Mike},
   year={2009},
   month=Aug, pages={581–600} }

@phdthesis{chow2001noncommutative,
  author     = {ChakOn Chow},
  title      = {Noncommutative symmetric functions of type B},
  school     = {Massachusetts Institute of Technology},
  year       = {2001},
  address    = {Cambridge, MA},
  type       = {Ph.D. thesis},
  department = {Department of Mathematics}
}

@book{oxley2006matroid,
  author    = {Oxley, James G.},
  title     = {Matroid Theory},
  series    = {Oxford Graduate Texts in Mathematics},
  volume    = {3},
  publisher = {Oxford University Press},
  year      = {2006},
  edition   = {2nd},
  address   = {Oxford},
  isbn      = {978-0199202508}
}

@article{Gebhard2001,
  author  = {Gebhard, David D. and Sagan, Bruce E.},
  title   = {A Chromatic Symmetric Function in Noncommuting Variables},
  journal = {Journal of Algebraic Combinatorics},
  year    = {2001},
  month   = may,
  volume  = {13},
  number  = {3},
  pages   = {227--255},
  issn    = {1572-9192},
  doi     = {10.1023/A:1011258714032},
  url     = {https://doi.org/10.1023/A:1011258714032}
}

@article{STANLEY1995166,
title = {A Symmetric Function Generalization of the Chromatic Polynomial of a Graph},
journal = {Advances in Mathematics},
volume = {111},
number = {1},
pages = {166-194},
year = {1995},
issn = {0001-8708},
doi = {https://doi.org/10.1006/aima.1995.1020},
url = {https://www.sciencedirect.com/science/article/pii/S0001870885710201},
author = {R.P. Stanley}
}

@article{Edmonds1965,
  author  = {Edmonds, Jack},
  title   = {Minimum partition of a matroid into independent subsets},
  journal = {Journal of Research of the National Bureau of Standards Section B Mathematics and Mathematical Physics},
  year    = {1965},
  volume  = {69B},
  number  = {1--2},
  pages   = {67--72},
  doi     = {10.6028/jres.069b.004}
}

@book{AguiarMahajan2017,
  author    = {Aguiar, Marcelo and Mahajan, Swapneel},
  title     = {Topics in Hyperplane Arrangements},
  series    = {Mathematical Surveys and Monographs},
  volume    = {226},
  publisher = {American Mathematical Society},
  address   = {Providence, RI},
  year      = {2017},
  doi       = {10.1090/surv/226}
}

\end{document}